\documentclass[12pt,reqno,fleqn]{amsart}  
\usepackage{tikz}
\usepackage{amsmath,amstext,amsthm,amssymb,amsxtra}
\usepackage[top=1.5in, bottom=1.5in, left=1.25in, right=1.25in]	{geometry}
\usepackage[T1]{fontenc}
\usepackage{lmodern}

\usepackage{graphics}
\graphicspath{{./images/}}
\usepackage{mathrsfs}

\usepackage{mathtools}
\mathtoolsset{showonlyrefs,showmanualtags} 

\usepackage{hyperref}
\hypersetup{
	colorlinks=true,
	linkcolor=blue,
	citecolor=magenta,
	filecolor=magenta,
	urlcolor=cyan
}

\usepackage[msc-links]{amsrefs}  

\newtheorem{theorem}{Theorem}[section]
\newtheorem{proposition}[theorem]{Proposition}
\newtheorem{lemma}[theorem]{Lemma}
\newtheorem{corollary}[theorem]{Corollary}
\newtheorem{OldTheorem}{Theorem}
\theoremstyle{definition}
\newtheorem{definition}[theorem]{Definition}
\theoremstyle{definition}

\theoremstyle{remark}
\newtheorem{remark}[theorem]{Remark}

\def\ZF{\ensuremath{\mathcal F}}

\def\supp{{\rm supp\,}}

\def\dist{{\rm dist}}
\def\ZU{\ensuremath{\mathfrak U}}

\def\ZS{\ensuremath{\mathcal S}}
\def\MM{\ensuremath{\mathcal M}}

\def\ZZ{\ensuremath{\mathbb Z}}
\def\ZI{\ensuremath{\textbf 1}}
\def\x{\ensuremath{\textbf x}}
\def\y{\ensuremath{\textbf y}}

\def\t{\ensuremath{\textbf t}}
\def\h{\ensuremath{\textbf h}}
\def\j{\ensuremath{\textbf j}}
\def\i{\ensuremath{\textbf i}}
\def\k{\ensuremath{\textbf k}}
\def\n{\ensuremath{\textbf n}}
\def\m{\ensuremath{\textbf m}}
\def\bxi{\ensuremath{\boldsymbol \xi}}
\def\ZN{\ensuremath{\mathbb N}}

\def\zT{\ensuremath{\mathcal T}}
\def\ZR{\ensuremath{\mathbb R}}

\def\ZT{\ensuremath{\mathbb T}}

\def\ZL{\ensuremath{\mathcal L}}
\def\ZD{\ensuremath{\mathcal D}}
\def\ZH{\ensuremath{\mathcal H}}

\def\ZE{\ensuremath{\mathbb E}}

\numberwithin{equation}{section}
\def\md#1#2\emd{\ifx0#1
	\begin{equation*} #2 \end{equation*}\fi
	\ifx1#1\begin{equation}#2\end{equation}\fi
	\ifx2#1\begin{align*}#2\end{align*}\fi
	\ifx3#1\begin{align}#2\end{align}\fi
	\ifx4#1\begin{gather*}#2\end{gather*}\fi
	\ifx5#1\begin{gather}#2\end{gather}\fi
	\ifx6#1\begin{multline*}#2\end{multline*}\fi
	\ifx7#1\begin{multline}#2\end{multline}\fi
	\ifx8#1\begin{multline*}\begin{split}#2\end{split}\end{multline*}\fi
	\ifx9#1\begin{multline}\begin{split}#2\end{split}\end{multline}\fi
}
\newcommand {\e }[1]{\eqref{#1}}
\newcommand {\lem }[1]{Lemma \ref{#1}}
\newcommand {\rem }[1]{Remark \ref{#1}}
\newcommand {\cor }[1]{Corollary \ref{#1}}
\newcommand {\pro }[1]{Proposition \ref{#1}}
\newcommand {\trm }[1]{Theorem \ref{#1}}

\newcommand {\sect }[1]{Section \ref{#1}}
\newcommand {\df }[1]{Definition \ref{#1}}

\title{On maximal Fourier multipliers over dyadic blocks}
\author{Anna Kamont}
\address{Institute of Mathematics, Polish Academy of Sciences, ul. Abrahama 18, 81--825 Sopot, Poland}
\email{anna.kamont@impan.pl}
\author{Grigori A. Karagulyan}
\address{Faculty of Mathematics and Mechanics, Yerevan State
	University, Alex Manoogian, 1, 0025, Yerevan, Armenia} 
\email{g.karagulyan@ysu.am}
\author{Michael T. Lacey}
\address{School of Mathematics, Georgia Institute of Technology, Atlanta GA 30332, USA}
\email {lacey@math.gatech.edu}


\begin{document}
	
	\begin{abstract}
		Let $\{G_k\}_{k\ge1}$ be a sequence of subsets of $\ZR^d$, each of which is a union of dyadic rectangles
		$D_\n=\{\bxi:\ 2^{n_j}<|\xi_j|\le 2^{n_j+1},\ 1\le j\le d\}$, $\n\in\ZZ^d$, and let $\zT_{G_k}$ be the Fourier projection
		$\widehat{\zT_{G_k}f}=\ZI_{G_k}\widehat f$.  We prove that the maximal operator
		$\zT^*f=\sup_k|\zT_{G_k}f|$ has the same $L^p$ and $L^{p,\infty}$ operator norms, up to constants
		depending only on $d$ and $p$, as the corresponding maximal operator $\ZH^*f=\sup_k|\sum_{\n:\,D_\n\subset G_k}\Delta H_\n f|$ associated with the $d$-dimensional Haar system, where $\Delta H_\n$ is the orthogonal projection onto the $\n$-th block of Haar functions.  More generally, the same
		transference principle holds for an arbitrary family of multipliers that are constant on dyadic
		rectangles, and for a broad class of kernel operators.  As applications we obtain the sharp bound
		$(\log N)^{d/2}$ for the maximal operators over $N$ dyadic block multipliers on $\ZR^d$.
	\end{abstract}
	
	\maketitle
	
	\section{Introduction}
	
	\subsection{Maximal operators over families of singular integrals}
	Let $\{T_k\}$ be a finite or infinite family of operators that are bounded on $L^p$, and let
	$T^*f=\sup_k|T_kf|$ be the associated maximal operator.  For a finite family $\{T_k\}_{k=1}^N$ the basic
	question is to determine the optimal constant $c(N)$ in the bound
	\begin{equation}\label{r22}
		\left\|T^*\right\|_{L^p\to L^p}\le c(N)\max_{1\le k\le N}\left\|T_k\right\|_{L^p\to L^p}.
	\end{equation}
	In the absence of any additional assumptions on the operators $T_k$, the only available bound is the trivial one $c(N)\le N^{1/p}$, which follows from $\|T^*f\|_p^p\le\sum_{k\le N}\|T_kf\|_p^p$ and which is in general best possible. The interest of \e{r22} lies in the fact that for structured families one can often do better, and get logarithmic estimates for the constant $c(N)$. The model case is the classical Menshov-Rademacher $L^2$ inequality, in which the operators $T_k$ are the partial-sum operators associated with an arbitrary orthonormal system and $c(N)\lesssim \log N$. 
	
	Logarithmic bounds often arise in the study of directional operators in the plane associated with a set of directions $\Theta=\{\theta_1,\ldots,\theta_N\}\subset S^1$.  For the directional maximal functions, Nagel, Stein
	and Wainger \cite{NSW} proved that $c(N)$ is bounded uniformly when $\Theta$ is lacunary, while for an
	arbitrary $\Theta$ the optimal bound $c(N)\lesssim\log N$ is due to Katz \cite{Katz}; see also
	\cite{ASV, Bat, KaLa1}.  For the directional Hilbert transforms $H_\theta$ the picture is different.  The second author \cite{Kar4} proved the lower bound
	$c(N)\gtrsim \sqrt{\log N}$, valid for every set of $N$ directions, while the upper bound $c(N)\lesssim \log N$ on $L^2$ trivially follows from the Menshov-Rademacher inequality. Demeter and Di Plinio
	\cite{Dem} extended this logarithmic upper bound to $2<p<\infty$, considering general H\"ormander-Mikhlin operators. For equidistributed directions Demeter \cite{Dem1} had shown the matching lower bound $c(N)\gtrsim\log N$ on $L^2$, so that the logarithm is sharp there. For a lacunary set of $N$ directions \cite{Dem} proves also the sharp bound $\|H_\Theta\|_{L^p\to L^p}\lesssim_p\sqrt{\log N}$ for all $1<p<\infty$.  Their proof of the lacunary case
	proceeds by using the Chang--Wilson--Wolff inequality \cite{CWW} to dominate the maximal operator by a
	square function, at a cost of exactly $\sqrt{\log N}$; see also \cite{PlPa} for the extension of this result to higher order lacunary sets of directions.
	
	In the general setting of Calder\'on--Zygmund operators the second and third
	authors proved in \cite{KaLa} that for Calder\'on--Zygmund operators $T_k$, $k=1,2,\ldots,N$, in \e{r22} with uniformly bounded parameters
	it holds the bound $c(N)\lesssim \log N$.
	This bound in fact follows from a more general result of \cite{KaLa} concerning sparse operators, and it
	applies in particular to directional Calder\'on--Zygmund operators on $\ZR^d$.  It can, however, be improved to $\sqrt{\log N}$
	under additional structural assumptions.  The first result of this kind is due to Grafakos, Honz\'ik and
	Seeger \cite{GHS}, for Fourier multiplier operators on $\ZR^d$ whose symbols satisfy a
	Mikhlin--H\"ormander condition uniformly.  A second was obtained by the first two authors \cite{KaKa} for
	operators of the form $T_k(f)=\sum_{j}\lambda_{k,j}\langle f,\phi_j\rangle \phi_j$, where $\{\phi_j\}$ is
	a general wavelet type orthonormal system on $[0,1]$ and $|\lambda_{k,j}|\le 1$; a similar bound for
	martingale transforms was obtained earlier by the second author \cite{Kar1}.  A common feature of
	\cite{GHS}, \cite{KaKa} and \cite{Kar1} is a square function estimate combined with an exponential
	(subgaussian) distributional inequality.  Finally, we mention \cite{KLN}, where $\sqrt{\log N}$ bound was proved for maximal Calder\'on--Zygmund
	operators having Littelwood-Paley type decomposition; that paper is the direct predecessor of
	the present one.

	\subsection{The main result}
	Recall that the Haar system on the real line is the wavelet basis generated by
	\begin{equation*}
		h(x)=\left\{
		\begin{array}{rcl}
			1&\hbox{ if }& x\in [0,1/2),\\
			-1&\hbox{ if }& x\in [1/2,1),\\
			0&\hbox{ otherwise, }&
		\end{array}
		\right.
	\end{equation*}
	namely the orthonormal system
	\begin{equation}
		h_{n,k}(x)=2^{n/2}h(2^nx-k),\quad n\in \ZZ, \quad k\in \ZZ .
	\end{equation}
	The $d$-dimensional Haar system is the tensor product of $d$ copies of the one-dimensional system:
	\begin{align}
		&h_{\n,\k}(\x)=h_{n_1,k_1}(x_1)\cdot \ldots \cdot h_{n_d,k_d}(x_d),\text{ where}\\
		& \x=(x_1,\ldots,x_d)\in \ZR^d,\quad \n=(n_1,\ldots,n_d)\in \ZZ^d,\quad \k=(k_1,\ldots,k_d)\in \ZZ^d .
	\end{align}
	For $\n\in\ZZ^d$ let $\Delta H_\n$ denote the orthogonal projection of $L^2(\ZR^d)$ onto the closed
	subspace spanned by the $\n$-th Haar block $\{h_{\n-\mathbf 1,\k}:\, \k\in \ZZ^d\}$, where $\mathbf 1=(1,\ldots,1)$.  The Fourier analytic
	counterpart of $\Delta H_\n$ is the multiplier operator 
	\begin{equation}\label{sharpblock}
		\widehat {\zT_\n (f)}=\ZI_{D_\n}\cdot \hat f,
	\end{equation}
	associated with the dyadic rectangle
	\begin{equation}\label{Dn}
		D_\n=\{\bxi=(\xi_1,\ldots,\xi_d)\in \ZR^d:\, 2^{n_j}< |\xi_j|\le 2^{n_j+1},\ 1\le j\le d\},\quad \n\in \ZZ^d .
	\end{equation}
	Both $\{\Delta H_\n\}_{\n\in\ZZ^d}$ and $\{\zT_\n\}_{\n\in\ZZ^d}$ are families of mutually orthogonal
	projections summing to the identity, and both satisfy the Littlewood--Paley inequalities; the first is a
	product martingale decomposition, the second the classical product Littlewood--Paley decomposition.
	
	Throughout the paper $a\lesssim b$ means $a\le c\cdot b$ with a constant $c$ depending only on the
	dimension $d$, the exponent $p$, and the parameters of the kernels involved; $a\sim b$ means $a\lesssim b$
	and $b\lesssim a$. Our main result is the following.  Note that the two maximal operators act on different objects --- one is
	a Fourier multiplier operator with a discontinuous symbol, the other a martingale transform --- and that
	the statement is an equivalence of operator norms for \emph{each fixed} coefficient array, not merely a
	comparison of uniform bounds.
	\begin{theorem}\label{T1}
		Let $\Lambda=\{\lambda_{k}(\n):\, k\in\ZN,\, \n\in \ZZ^d\}$ be a double sequence with
		$|\lambda_{k}(\n)|\le 1$, and let $1<p<\infty$.  Then the maximal operators 
		\begin{align*}
			\zT_\Lambda^*(f)=\sup_{k\ge 1}\left|\sum_{\n\in \ZZ^d} \lambda_{k}(\n)\zT_\n(f)\right|,\qquad \ZH_\Lambda^*(f)=\sup_{k\ge 1}\left|\sum_{\n\in \ZZ^d} \lambda_{k}(\n) \Delta H_\n(f)\right|
		\end{align*}
		satisfy
		\begin{align}
			&\left\|\zT_\Lambda^*\right\|_{L^p\to L^p}\sim \left\|\ZH_\Lambda^*\right\|_{L^p\to L^p},\label{T1-strong}\\
			&\left\|\zT_\Lambda^*\right\|_{L^p\to L^{p,\infty}}\sim   \left\|\ZH_\Lambda^*\right\|_{L^p\to L^{p,\infty}}.\label{T1-weak}
		\end{align}
	\end{theorem}
	Taking $\lambda_k=\ZI_{S_k}$ for sets $S_k\subset\ZZ^d$ recovers the formulation of the abstract, with
	$G_k=\bigcup_{\n\in S_k}D_\n$.
	
	\trm{T1} is deduced from a more flexible principle, \trm{T2} below, which applies to an arbitrary family
	of operators \emph{subordinate} to a family of Calder\'on--Zygmund kernels adapted to the dyadic scales;
	see \df{subord}.  \trm{T2} contains both \trm{T1} and the corresponding statement for smooth
	Littlewood--Paley decompositions.  A periodic version of \trm{T1}, for the dyadic block partial sums of
	trigonometric Fourier series, is given in \sect{S5}.

	Combining \trm{T1} and \trm{T5} below, which yields a $D^d$ bound for $d$-multiple martingale transforms with coefficients from $D$-smooth Banach spaces,  we will prove the following sharp estimate for the maxima of $N$ dyadic block multiplier operators, stated in \trm{T4}. 
	
	For $N\in\ZN\cup\{\infty\}$ let $\ZL_N^d$ denote the set of arrays
	$\Lambda=\{\lambda_k(\n):\,1\le k\le N\}$ with $|\lambda_k(\n)|\le1$, the index $\n$ running over
	$\ZZ^d$ in the setting of \trm{T1} and over $\ZN_0^d$ in that of \trm{T3}, in the periodic case. We prove 
	\begin{theorem}\label{T4}
		Let $d\ge1$, $1<p<\infty$ and $N\ge2$. Then 
		\begin{equation}\label{t3}
			\sup_{\Lambda\in \ZL_N^d}\big\|\ZH^*_\Lambda\big\|_{L^p(\ZR^d)\to L^p(\ZR^d)}
			\sim \sup_{\Lambda\in \ZL_N^d}\big\|\zT^*_\Lambda\big\|_{L^p(\ZR^d)\to L^p(\ZR^d)}
			\sim\big(1+\log N\big)^{d/2}.
		\end{equation}
	\end{theorem}
	
	\sect{S2} contains the one-dimensional kernel estimates; the key point is the pointwise bound of
	\lem{pointwise}, which shows that the composition $\Delta H_n\circ\ZU_{n+h}$ of a Haar block projection
	with a kernel operator at a different scale is dominated by $\gamma^{|h|}$ times a maximal function, with
	a constant $0<\gamma<1$.  \sect{S3} tensorizes this and proves the transference principle \trm{T2}.  \sect{S4} deduces
	\trm{T1}.  \sect{S5} treats the periodic case.  \sect{S6} contains the proofs of \trm{T4} and \trm{T5} on above mentioned $d$-multiple martingale transforms and in \sect{S7} we apply \trm{T3} (periodic case) to obtain Weyl multipliers for certain orthonormal systems of dyadic block polynomials.

	\section{Transition operators in one dimension}\label{S2}
	\subsection{Kernels and operators}
	Let $\mu,\delta>0$ be fixed and let
	\begin{equation}\label{r37}
		K_n(x,y)\in L^\infty (\ZR^2),\quad n\in \ZZ,
	\end{equation} 
	be a sequence of kernels satisfying
	\begin{align}
		&\textbf{K1)}\quad|K_n(x, y)|\le \mu\cdot\frac{2^{n}}{(1+2^n|x-y|)^{1+\delta}},\label{K1}\\
		&\textbf{K2)}\quad |K_n(x, y) - K_n(x, y')|\le \mu\cdot\frac{2^{n} (2^n|y-y'|)^\delta}{(1+2^n|x-y|)^{1+\delta}}\\
		&\qquad \qquad\qquad \text{ whenever }|x-y| > 2|y-y'|,\label{K2}\\
		&\textbf{K3)}\quad\int_{\ZR} K_n(x, y)\, dy =0\quad\text{for every }x\in\ZR,\label{K3}\\
		&\textbf{K4)}\quad \text{K1)--K3) also hold with the roles of the variables $x$ and $y$ interchanged.}\label{K4}
	\end{align}
	We associate with these kernels the operators
	\begin{align}
		\ZU_nf(x)=\int_\ZR K_n(x,y)f(y)\,dy. \label{y26}
	\end{align}
	Property K1) implies that these operators are bounded on $L^p(\ZR)$ for $1\le p\le\infty$, uniformly in
	$n$, and that they admit the pointwise domination $|\ZU_nf|\lesssim\mu\,\MM f$ by the Hardy--Littlewood
	maximal function.
	
	Together with \e{y26} we consider the Haar averaging and difference operators
	\begin{align}
		H_nf(x)=\frac{1}{|I_n(x)|}\int_{I_n(x)} f(t)\,dt,\qquad \Delta H_nf(x)=H_nf(x)-H_{n-1}f(x),\label{r15}
	\end{align}
	where $I_n(x)$ is the unique dyadic interval of length $2^{-n}$ containing $x$.  Thus $\Delta H_n$ is the
	orthogonal projection onto the $n$-th Haar block.  The operators effecting the transition between the two
	families are 
	\begin{align}
		&T_{h,n}f(x)=\Delta H_{n}\big(\ZU_{n+h}f\big)(x),\quad n,h\in \ZZ,\label{Thn}\\
		&T_hf(x)=\sum_{n\in \ZZ} T_{h,n}f(x),\quad h\in \ZZ.\label{y1}
	\end{align}

	\subsection{Preliminary estimates}
	Throughout this subsection we fix $h,n\in\ZZ$ and write $m=n+h$.
	
	\emph{\textbf{1.}}  The operator $T_{h,n}$ has the integral representation
	\begin{equation}\label{repn}
		T_{h,n}f(x)=\int_\ZR K_{h,n}(x,t)f(t)\,dt,
	\end{equation}
	with kernel
	\begin{align}
		K_{h, n}(x,t)&=\frac{1}{|I_{n}(x)|}\int_{I_{n}(x)}K_{n+h}(u,t)\,du-\frac{1}{|I_{n-1}(x)|}\int_{I_{n-1}(x)}K_{n+h}(u,t)\,du\\
		&=2^{n}\int_{I_{n}(x)}K_{n+h}(u,t)\,du-2^{n-1}\int_{I_{n-1}(x)}K_{n+h}(u,t)\,du.\label{y19}
	\end{align}
	Since $I_n(x)\subset I_{n-1}(x)$, the right hand side of \e{y19} is the difference of the mean values of
	$K_{n+h}(\cdot,t)$ over two nested intervals. Thus we have the elementary but basic bound
	\begin{equation}\label{osc}
		|K_{h,n}(x,t)|\le \max_{u,u'\in I_{n-1}(x)}\big|K_{n+h}(u,t)-K_{n+h}(u',t)\big| .
	\end{equation}
	Note also that $K_{h,n}(\cdot,t)$ is constant on every dyadic interval of length $2^{-n}$.
	
	\emph{\textbf{2.}}  Without loss of generality K2) may be assumed only under the additional restriction
	$2^n|y-y'|\le 1$, since in the opposite case the inequality follows from K1) after adjusting $\mu$.  Granting
	this, a kernel satisfying K1) and K2) also satisfies, for every $0<\beta\le \delta$,
	\begin{equation}\label{u2}
		|K_n(x, y) - K_n(x, y')|\lesssim \frac{2^{n} (2^n|y-y'|)^\beta}{(1+2^n|x-y|)^{1+\delta}},\quad |x-y|>2|y-y'| ,
	\end{equation}
	and likewise with $x$ and $y$ interchanged, by K4).  We shall use \e{u2} with $\beta=\delta/2$.
	
	\emph{\textbf{3.}}  We fix once and for all the near field
	\begin{equation}\label{J0}
		J_0=J_0(n,x):=9I_{n-1}(x),
	\end{equation}
	the union of $I_{n-1}(x)$ with its four neighbours of the same length on each side, so that
	$|J_0|=18\cdot2^{-n}$.  If $t\notin J_0$ and $u,u'\in I_{n-1}(x)$, then
	\begin{equation}\label{farcond}
		|u-t|\ge 8\cdot 2^{-n}>2|u-u'| \qquad\text{and}\qquad |u-t|\sim|x-t|\ge 8\cdot 2^{-n},
	\end{equation}
	since $|u-u'|\le 2^{-n+1}$ and $|x-u|\le 2^{-n+1}$.  Thus \e{u2} is applicable in the first variable
	whenever $t\notin J_0$, and only there; this is why the near field has to be taken slightly larger than
	$I_{n-1}(x)$.
	
	\emph{\textbf{4.}}  Let $t\notin J_0$.  If $h\ge0$, then $2^{n+h}|x-t|\ge 2^{h+3}\ge1$ and
	$2^{n+h}|u-u'|\le 2^{h+1}$, so applying \e{osc} and \e{u2} in the first variable with $\beta=\delta/2$,
	\begin{align}
		|K_{h, n}(x,t)|
		&\lesssim \frac{2^{n+h}\,2^{h\delta/2}}{(2^{n+h}|x-t|)^{1+\delta}}\\
		&=\frac{2^{h\delta/2}}{2^{(n+h)\delta}\,|x-t|^{1+\delta}}
		=\frac{1}{2^{n\delta}\cdot 2^{h\delta/2}\cdot |x-t|^{1+\delta}} .\label{y12}
	\end{align}
	If instead $h<0$, then $2^{n+h}|u-u'|\le 2^{h+1}\le1$ and we may use the full exponent $\beta=\delta$:
	\begin{align}
		|K_{h, n}(x,t)|
		\lesssim \frac{2^{n+h}(2^{n+h}\cdot 2^{-n+1})^\delta}{(1+2^{n+h}|x-t|)^{1+\delta}}
		\lesssim 2^{h\delta}\cdot\frac{2^{n+h}}{(1+2^{n+h}|x-t|)^{1+\delta}} .\label{y14}
	\end{align}
	On the near field $J_0$ no smoothness is available, and we shall use instead the two bounds supplied by
	\e{y13} below and, for $h<0$, the trivial consequence of K1),
	\begin{align}
		|K_{h,n}(x,t)|&\le 2^{n-1}\!\!\int_{I_{n-1}(x)}\!\!|K_{n+h}(u,t)|\,du\\
		&\qquad\qquad \qquad +2^{n}\!\!\int_{I_{n}(x)}\!\!|K_{n+h}(u,t)|\,du\\
		&\lesssim 2^{n+h},\qquad t\in\ZR .\label{trivbd}
	\end{align}
	
	\emph{\textbf{5.}}  For any interval $I=(a,b)\subset \ZR$ and any $t\in\ZR$,
	\begin{align}
		\left|\int_IK_{n+h}(u,t)\,du\right|\lesssim \frac{1}{\big(1+2^{n+h}\min\{|t-a|,|t-b|\}\big)^{\delta}} .\label{y22}
	\end{align}
	Here the integration is in the \emph{first} variable, so we use the hypothesis K4).  Indeed, if $t\le a$
	then by K1) with the variables interchanged,
	\begin{align}
		\left|\int_IK_{n+h}(u,t)\,du\right|\le \int_a^{+\infty} \frac{\mu\,2^{n+h}\,du}{(1+2^{n+h}|u-t|)^{1+\delta}}\lesssim \frac{1}{(1+2^{n+h}|t-a|)^{\delta}},
	\end{align}
	and symmetrically for $t\ge b$.  If $t\in(a,b)$, then by the cancellation K3) in the first variable,
	\begin{align}
		\left|\int_IK_{n+h}(u,t)\,du\right|&=\left|\int_b^{+\infty} K_{n+h}(u,t)\,du+\int_{-\infty}^a K_{n+h}(u,t)\,du\right|\\
		&\lesssim \frac{1}{\big(1+2^{n+h}\min\{|t-a|,|t-b|\}\big)^{\delta}} .
	\end{align}
	Since the endpoints of $I_{n-1}(x)$ and of $I_n(x)$ all lie in $2^{-n}\ZZ$, applying \e{y22} to each of
	the two integrals in \e{y19} gives
	\begin{align}
		|K_{h, n}(x,t)|\lesssim \frac{2^n}{(1+2^{n+h}d_{n}(t))^\delta},\qquad t\in \ZR,\ h\in \ZZ,\label{y13}
	\end{align}
	where $d_{n}(t)=\dist(t,2^{-n}\ZZ)=\min_{j\in\ZZ}|t-j2^{-n}|$.
	
	\emph{\textbf{6.}}  For $1\le q<\infty$ let
	\begin{equation}\label{r24}
		\MM_q (f)(x)=\sup_{I\ni x}\left(\frac{1}{|I|}\int_I|f|^q\right)^{1/q},
	\end{equation}
	the supremum being over all open cubes $I\subset\ZR^d$ containing $x$; for $q=1$ we write $\MM$.  In
	$\ZR^d$ we shall also need the \emph{strong} maximal operator $\MM_q^{S}$, obtained by iterating the
	one-dimensional operators $\MM_q$ in each coordinate.  Recall the Fefferman--Stein vector valued maximal
	inequality (see \cite{Ste1}*{Ch.~II}),
	\begin{align}
		&\left\|\Big(\sum_{k\ge1}  |\MM_q g_k|^2\Big)^{1/2}\right\|_p\\
		&\qquad\qquad  \lesssim \left\|\Big(\sum_{k\ge1}  |g_k|^2\Big)^{1/2}\right\|_p,
		\quad  1<p<\infty,\ 1\le  q<\min\{2,p\} ,\label{u41}
	\end{align}
	and note that iterating \e{u41} in each coordinate gives the same inequality for $\MM_q^{S}$ on $\ZR^d$.
	
	\emph{\textbf{7.}}  Finally we recall the Littlewood--Paley inequality for the Haar system,
	\begin{align}
		\left\|\Big(\sum_{n\in \ZZ}|\Delta H_n f|^2\Big)^{1/2}\right\|_p\sim \|f\|_p,\quad 1<p<\infty,\label{y21}
	\end{align}
	and its $d$-dimensional analogue over $\n\in\ZZ^d$, which follows from \e{y21} by iteration.
	
	\subsection{The pointwise estimate}
	The following is the key lemma of the paper.  It says that $\Delta H_n$ and $\ZU_{n+h}$ are almost
	orthogonal, in the strong sense of a pointwise bound with geometric gain in $|h|$.
	\begin{lemma}\label{pointwise}
		Let $\{K_n\}$ satisfy K1)--K4) and let $q>1$ satisfy $q'\delta\ge2$, where $q'=q/(q-1)$.  Then there is
		a constant $\gamma=\gamma(\delta,q)\in(0,1)$ such that
		\begin{equation}\label{point}
			\int_\ZR\big|K_{h,n}(x,t)\big|\,|g(t)|\,dt\lesssim \gamma^{|h|}\,\MM_q (g)(x),\qquad x\in\ZR,\ n,h\in\ZZ,
		\end{equation}
		for every $g\in L^q_{\rm loc}(\ZR)$ for which the right hand side is finite.  In particular
		$|T_{h,n}g(x)|\lesssim\gamma^{|h|}\MM_q(g)(x)$.  One may take $\gamma=2^{-c}$ with
		$c=\min\{\delta/2,\,1,\,1/q'\}$.
	\end{lemma}
	\begin{proof}
		Throughout, $J_0=9I_{n-1}(x)$ is the near field \e{J0}, of measure $18\cdot 2^{-n}$, and we set
		$J_k=2^kJ_0$ for $k\ge1$, so that $|J_k|\sim 2^{k-n}$ and $|t-x|\gtrsim 2^{k-n}$ for
		$t\in J_k\setminus J_{k-1}$.  We write
		\begin{equation}
			\int_\ZR|K_{h,n}(x,t)||g(t)|\,dt=\int_{J_0}+\sum_{k\ge1}\int_{J_k\setminus J_{k-1}}=:A+B .
		\end{equation}
		
		\emph{The case $h<0$.}  On the near field we use \e{trivbd}:
		\begin{equation}\label{y15a}
			A\lesssim 2^{n+h}\int_{J_0}|g|\lesssim 2^{n+h}\cdot 2^{-n}\,\MM g(x)=2^{h}\,\MM g(x)=2^{-|h|}\MM g(x) .
		\end{equation}
		On the far field \e{y14} applies, and the resulting kernel is an integrable approximate identity of
		scale $2^{-(n+h)}$ because $\delta>0$:
		\begin{equation}\label{y15}
			B\lesssim 2^{h\delta}\int_{\ZR} \frac{2^{n+h}\,|g(t)|}{(1+2^{n+h}|x-t|)^{1+\delta}}\,dt
			\lesssim 2^{-|h|\delta}\, \MM g(x) .
		\end{equation}
		Adding \e{y15a} and \e{y15} gives $A+B\lesssim 2^{-|h|\min\{\delta,1\}}\MM g(x)\le\gamma^{|h|}\MM_q g(x)$.
		
		\emph{The case $h\ge0$.}  For the far field we use \e{y12}.  Since $|J_k|\sim 2^{k-n}$,
		\begin{align}
			B&\lesssim \frac{1}{2^{n\delta}\cdot 2^{h\delta/2}}\sum_{k\ge 1} \int_{J_k\setminus J_{k-1}}\frac{|g(t)|}{|t-x|^{1+\delta}}\,dt\\
			&\lesssim\frac{1}{2^{n\delta}\cdot 2^{h\delta/2}}\sum_{k\ge 1}\frac{1}{2^{(k-n)(1+\delta)}}\int_{J_k}|g|\\
			& \lesssim \frac{\MM g(x)}{2^{n\delta}\cdot 2^{h\delta/2}}\sum_{k\ge 1}\frac{2^{k-n}}{2^{(k-n)(1+\delta)}}\\
			&= \frac{\MM g(x)}{2^{n\delta}\cdot 2^{h\delta/2}}\sum_{k\ge 1}2^{-(k-n)\delta}\\
			&\lesssim 2^{-h\delta/2}\,\MM g(x),\label{y7}
		\end{align}
		because $\sum_{k\ge1}2^{-(k-n)\delta}\lesssim 2^{n\delta}$.	For the near field we use \e{y13} and H\"older's inequality.  Since $|J_0|\sim2^{-n}$,
		\begin{align}
			A&\le \left(\int_{J_0}|g|^q\right)^{1/q}\cdot \left(\int_{J_0} |K_{h,n}(x,t)|^{q'}dt\right)^{1/q'}\\
			&\lesssim  2^{-n/q}\,\MM_q (g)(x)\cdot  \left(\int_{J_0} \frac{2^{nq'}\,dt}{(1+2^{n+h}d_n(t))^{q'\delta}}\right)^{1/q'} .
		\end{align}
		The set $J_0$ is a union of $18$ dyadic intervals of length $2^{-n}$, so $d_n$ restricted to $J_0$
		attains each value in $[0,2^{-n-1}]$ at most $36$ times; as $q'\delta\ge2>1$,
		\begin{equation}
			\int_{J_0} \frac{dt}{(1+2^{n+h}d_n(t))^{q'\delta}}\lesssim \int_0^\infty\frac{ds}{(1+2^{n+h}s)^{q'\delta}}\lesssim 2^{-(n+h)} .
		\end{equation}
		Therefore, using $1/q+1/q'=1$,
		\begin{align}
			A\lesssim 2^{-n/q}\cdot 2^{n}\cdot 2^{-m/q'}\,\MM_q (g)(x)= 2^{-h/q'}\,\MM_q (g)(x).\label{u56}
		\end{align}
		Combining \e{y7} and \e{u56} and recalling $\MM\le \MM_q$ finishes the case $h\ge0$.
	\end{proof}
	
	\begin{remark}\label{gammap}
		The constant $\gamma$ depends on $\delta$ and on $q$, and in the applications below $q$ is chosen in
		terms of $p$; thus $\gamma=\gamma(\delta,p)$.  Any choice of $q$ with
		\begin{equation}\label{qchoice}
			1<q<\min\{2,p,p'\}\quad\text{and}\quad q'\delta\ge 2
		\end{equation}
		is admissible, and such a $q$ exists for every $\delta>0$ and $p>1$.
	\end{remark}

	\section{Several variables and the transference principle}\label{S3}
	\subsection{Tensor products}
	From now on we work on $\ZR^d$.  Given a sequence $\{K_n\}$ of one-dimensional kernels satisfying
	K1)--K4) we form the tensor products
	\begin{align}
		&K_\n(\x,\y)=K_{n_1}(x_1,y_1)\cdot\ldots\cdot K_{n_d}(x_d,y_d),\\
		& \ZU_\n(f)(\x)=\int_{\ZR^d} K_\n(\x, \y)f(\y)\, d\y,
	\end{align}
	for $\n=(n_1,\ldots,n_d)\in\ZZ^d$.  Likewise $\Delta H_\n$ denotes the $d$-dimensional Haar block
	projection, which is the composition of the one-dimensional projections $\Delta H_{n_j}$ acting in the
	separate variables $x_j$.  Operators acting in distinct variables commute (see \cite{Kar6}, Lemma 7), so
	\begin{align}
		T_{\h,\n}:=\Delta H_{\n}\circ\ZU_{\n+\h}=\big(\Delta H_{n_1}\circ\ZU_{{n_1+h_1}}\big)\circ \cdots \circ \big(\Delta H_{n_d}\circ \ZU_{n_d+h_d}\big),
	\end{align}
	the $j$-th factor acting in the variable $x_j$ only.  Consequently $T_{\h,\n}$ has the integral kernel
	\begin{equation}\label{prodker}
		K_{\h,\n}(\x,\t)=\prod_{j=1}^dK_{h_j,n_j}(x_j,t_j),
	\end{equation}
	and iterating \lem{pointwise} in each variable yields the $d$-dimensional pointwise bound
	\begin{equation}\label{pointd}
		\int_{\ZR^d}\big|K_{\h,\n}(\x,\t)\big|\,|g(\t)|\,d\t\ \lesssim\ \gamma^{\|\h\|_1}\,\MM^S_q(g)(\x),\qquad \|\h\|_1:=\sum_{j=1}^d|h_j| ,
	\end{equation}
	where $\MM^S_q$ is the strong maximal operator of \e{r24} and $q$ is as in \e{qchoice}.
	
	\subsection{Subordinate families}
	Fix an integer $\nu\ge0$ and write
	\begin{equation}
		\ZU^\pm_\n=\sum_{\j\in\ZZ^d,\ \|\j\|_\infty\le \nu}\ZU_{\n+\j} .
	\end{equation}
	\begin{definition}\label{subord}
		Let $1<p<\infty$.  A family $\{S_\n\}_{\n\in\ZZ^d}$ of bounded operators on $L^p(\ZR^d)$ is said to be
		\emph{subordinate} to $\{\ZU_\n\}$ with band $\nu$ if
		\begin{itemize}
			\item[(S1)] $S_\n=\ZU^\pm_\n S_\n$ and $S_\n=S_\n\ZU^\pm_\n$ for every $\n\in\ZZ^d$;
			\item[(S2)] the square function bounds
			\begin{equation}\label{S2eq}
				\Big\|\Big(\sum_{\n\in\ZZ^d}|S_\n f|^2\Big)^{1/2}\Big\|_{r}\lesssim \|f\|_{r},\qquad r\in\{p,p'\},
			\end{equation}
			hold both for $\{S_\n\}$ and for the family of adjoints $\{S_\n^*\}$.
		\end{itemize}
		The family is called \emph{dilation covariant} if $\sigma_\h^{-1}S_{\n+\h}\sigma_\h=S_\n$ for all
		$\n,\h\in\ZZ^d$, where $\sigma_\h f(\x)=f(2^{h_1}x_1,\ldots,2^{h_d}x_d)$.
	\end{definition}
	The Haar family $\{\Delta H_\n\}$ is dilation covariant, since $\sigma_\h$ maps the dyadic grid of
	generation $\n+\h$ onto that of generation $\n$; and so is the family $\{\zT_\n\}$ of \e{sharpblock},
	since $\sigma_\h$ dilates the Fourier transform by $2^{\h}$.  Note that $\sigma_\h$ is a bijection of
	$L^r(\ZR^d)$ with $\|\sigma_\h f\|_r=2^{-(h_1+\cdots+h_d)/r}\|f\|_r$, and likewise on $L^{r,\infty}$.
	
	Throughout this section we assume, as we may, that only finitely many of the numbers $\lambda_k(\n)$ are
	nonzero and that only finitely many indices $k$ occur; the general case then follows by Fatou's
	lemma, because restricting $\Lambda$ to a finite set $E$ of indices $\n$ increases the norm of $\ZH^*_\Lambda$, and in the reverse inequalities, where the $S_\n$ are mutually orthogonal projections, that of $S^*_\Lambda$, by at most a constant factor: the operators $\sum_{\n\in E}\Delta H_\n$ and $\sum_{\n\in E}S_\n$ are bounded on $L^p$ uniformly in $E$, by \e{y21} and (S2).  The series defining the operators $A_\h$, $B_\h$ of \pro{P1}
	converge unconditionally in $L^p$ for every $f\in L^p$.  For $A_\h$ this follows from the proof below, applied to finite partial sums; for $B_\h$ the partial sums
	are uniformly bounded by duality, and they converge on the finite sums of Haar blocks, which are dense in $L^p$.
	
	\begin{proposition}\label{P1}
		Let $\{S_\n\}$ be subordinate to $\{\ZU_\n\}$ with band $\nu$, and let $1<p<\infty$.  Then the
		operators
		\begin{equation}
			A_\h=\sum_{\n\in\ZZ^d}\Delta H_\n S_{\n+\h},\qquad B_\h=\sum_{\n\in\ZZ^d} S_{\n+\h}\Delta H_\n,\qquad \h\in\ZZ^d,
		\end{equation}
		satisfy
		\begin{equation}\label{y10}
			\|A_\h\|_{L^p\to L^p}+\|B_\h\|_{L^p\to L^p}\lesssim \gamma^{\|\h\|_1},
		\end{equation}
		where $\gamma=\gamma(\delta,p)\in(0,1)$ is the constant of \lem{pointwise} and the implied constant
		depends in addition on $\nu$ and on the constant in \e{S2eq}.
	\end{proposition}
	\begin{proof}
		We prove the bound for $A_\h$; the bound for $B_\h$ then follows by duality, because
		$B_\h^{*}=\sum_{\n}\Delta H_\n S^{*}_{\n+\h}$ is the operator $A_\h$ built from the family
		$\{S^{*}_\n\}$, which by (S1), (S2) and K4) is subordinate, with the same band $\nu$, to the family of
		adjoint kernel operators $\ZU^*_\n$; and $\|B_\h\|_{L^p\to L^p}=\|B^{*}_\h\|_{L^{p'}\to L^{p'}}$.
		
		Since $\Delta H_\m\Delta H_\n=0$ for $\m\neq\n$, we have $\Delta H_\n A_\h f=\Delta H_\n S_{\n+\h}f$, so
		the Littlewood--Paley inequality \e{y21} gives
		\begin{equation}\label{LPstart}
			\|A_\h f\|_p\sim\Big\|\Big(\sum_{\n}\big|\Delta H_\n S_{\n+\h}f\big|^2\Big)^{1/2}\Big\|_p .
		\end{equation}
		By (S1), $S_{\n+\h}=\ZU^\pm_{\n+\h}S_{\n+\h}$, whence
		\begin{equation}
			\Delta H_\n S_{\n+\h}f=\sum_{\|\j\|_\infty\le\nu}\Delta H_\n \ZU_{\n+\h+\j}\big(S_{\n+\h}f\big)=\sum_{\|\j\|_\infty\le\nu}T_{\h+\j,\,\n}\big(S_{\n+\h}f\big).
		\end{equation}
		There are at most $(2\nu+1)^d$ terms, and $\gamma^{\|\h+\j\|_1}\le \gamma^{-d\nu}\gamma^{\|\h\|_1}$ for
		$\|\j\|_\infty\le \nu$.  Hence \e{pointd} gives the pointwise bound
		\begin{equation}
			\big|\Delta H_\n S_{\n+\h}f\big|\lesssim_\nu \gamma^{\|\h\|_1}\,\MM^S_q\big(S_{\n+\h}f\big).
		\end{equation}
		Substituting this into \e{LPstart} and applying the Fefferman--Stein inequality \e{u41} for $\MM^S_q$
		with $q$ as in \e{qchoice}, and then (S2), we obtain
		\begin{align}
			\|A_\h f\|_p&\lesssim \gamma^{\|\h\|_1} \Big\|\Big(\sum_{\n} \big|\MM^S_q\big(S_{\n+\h}f\big)\big|^2\Big)^{1/2}\Big\|_p\\
			&\lesssim \gamma^{\|\h\|_1} \Big\|\Big(\sum_{\n} \big|S_{\n+\h}f\big|^2\Big)^{1/2}\Big\|_p
			= \gamma^{\|\h\|_1} \Big\|\Big(\sum_{\m} \big|S_{\m}f\big|^2\Big)^{1/2}\Big\|_p\lesssim\gamma^{\|\h\|_1} \|f\|_p .\label{y23}
		\end{align}
	\end{proof}
	
	\begin{remark}
		\pro{P1} is the only place where the kernel hypotheses are used, and it uses them solely through the
		pointwise bound \e{pointd}.  Observe also that the proof requires \emph{no} relation between
		$S_{\n}$ and $S_{\m}$ for $\n\ne\m$; the whole argument is carried by (S1), (S2) and \lem{pointwise}.
	\end{remark}
	
	\subsection{The transference theorem}
	\begin{theorem}\label{T2}
		Let $1<p<\infty$ and let $\{S_\n\}$ be subordinate to $\{\ZU_\n\}$ with band $\nu$.  Then for every
		$\Lambda=\{\lambda_k(\n)\}$ with $|\lambda_k(\n)|\le1$,
		\begin{align}
			&\left\|S_\Lambda^*\right\|_{L^p\to L^p}\lesssim \left\|\ZH_\Lambda^*\right\|_{L^p\to L^p},\label{main}\\
			&\left\|S_\Lambda^*\right\|_{L^p\to L^{p,\infty}}\lesssim \left\|\ZH_\Lambda^*\right\|_{L^p\to L^{p,\infty}},\label{main-weak}
		\end{align}
		where $S^*_\Lambda f=\sup_k\big|\sum_\n\lambda_k(\n)S_\n f\big|$, and the implied constants, here and in the reverse inequalities below, depend in addition on $\nu$ and on the constant in \e{S2eq}.
		If, in addition, the $S_\n$ are mutually orthogonal projections with $\sum_{\n}S_\n=I$, and the family
		$\{S_\n\}$ is dilation covariant, then the reverse inequalities also hold, so that
		\begin{align}
			\left\|S_\Lambda^*\right\|_{L^p\to L^p}\sim \left\|\ZH_\Lambda^*\right\|_{L^p\to L^p},\qquad
			\left\|S_\Lambda^*\right\|_{L^p\to L^{p,\infty}}\sim \left\|\ZH_\Lambda^*\right\|_{L^p\to L^{p,\infty}}.
		\end{align}
	\end{theorem}
	\begin{proof}
		Write $\Lambda_\h=\{\lambda_k(\n+\h)\}_{k,\n}$ for the shifted coefficient array.  Since
		$\sigma_\h^{-1}\Delta H_{\n+\h}\sigma_\h=\Delta H_\n$ and $\sigma_\h$ is an isomorphism of $L^p$ and of
		$L^{p,\infty}$ whose norm cancels against that of its inverse,
		\begin{equation}\label{shiftinv}
			\big\|\ZH^*_{\Lambda_\h}\big\|_{L^p\to L^p}= \big\|\ZH^*_{\Lambda}\big\|_{L^p\to L^p},\quad \big\|\ZH^*_{\Lambda_\h}\big\|_{L^p\to L^{p,\infty}}= \big\|\ZH^*_{\Lambda}\big\|_{L^p\to L^{p,\infty}}  .
		\end{equation}
		
		\emph{Proof of \e{main}.}  Using $\sum_\m \Delta H_\m=I$ and substituting $\m=\n-\h$,
		\begin{align}
			\sum_{\n}\lambda_k(\n)S_\n f=\sum_{\n}\lambda_k(\n)\sum_{\m}\Delta H_\m S_\n f
			=\sum_{\h}\sum_{\n}\lambda_k(\n)\Delta H_{\n-\h} S_\n f ,
		\end{align}
		and therefore
		\begin{equation}\label{y17}
			S^*_{\Lambda}(f)\le \sum_{\h\in \ZZ^d}\sup_{k}\Big|\sum_{\n}\lambda_k(\n)\Delta H_{\n-\h}S_\n (f)\Big| .
		\end{equation}
		Fix $\h$ and put $g_\h=A_\h f$.  Because the $\Delta H_\m$ are mutually orthogonal projections,
		$\Delta H_\m g_\h=\Delta H_\m S_{\m+\h}f$, and hence, replacing $\n$ by $\m+\h$,
		\begin{equation}\label{identify}
			\sum_{\m}\lambda_k(\m+\h)\,\Delta H_\m g_\h=\sum_{\n}\lambda_k(\n)\,\Delta H_{\n-\h}S_\n f .
		\end{equation}
		The left hand side is precisely the $k$-th term defining $\ZH^*_{\Lambda_\h}(g_\h)$.  Consequently, by
		\e{shiftinv} and \pro{P1},
		\begin{align}
			\Big\|\sup_{k}\Big|\sum_{\n}\lambda_k(\n)\Delta H_{\n-\h}S_\n f\Big|\Big\|_p
			&=\big\|\ZH^*_{\Lambda_\h}(A_\h f)\big\|_p
			\le \big\|\ZH^*_{\Lambda}\big\|_{L^p\to L^p}\cdot \|A_\h f\|_p\\
			&\lesssim \gamma^{\|\h\|_1}\,\big\|\ZH^*_{\Lambda}\big\|_{L^p\to L^p}\,\|f\|_p .\label{y18}
		\end{align}
		Summing \e{y18} over $\h\in\ZZ^d$ and using $\sum_{\h\in\ZZ^d}\gamma^{\|\h\|_1}<\infty$ gives \e{main}.
		
		The weak type bound \e{main-weak} follows in the same way, once one replaces the quasi-norm of
		$L^{p,\infty}$ by the equivalent norm
		$\|f\|_{(p,\infty)}=\sup_{0<|E|<\infty}|E|^{-1/p'}\int_E|f|$, which satisfies the triangle inequality
		for $p>1$ and obeys $\|f\|_{p,\infty}\le \|f\|_{(p,\infty)}\le p'\,\|f\|_{p,\infty}$; see
		\cite{Graf}*{Ch.~1}.  With this normalization the sum over $\h$ in \e{y17} may be estimated termwise
		exactly as above.
		
		\emph{Proof of the reverse inequalities.}  Assume now that the $S_\n$ are mutually orthogonal
		projections with $\sum_\n S_\n=I$ and that the family is dilation covariant; the latter gives, as in
		\e{shiftinv}, $\|S^*_{\Lambda_\h}\|_X=\|S^*_\Lambda\|_X$.  Inserting $I=\sum_\m S_\m$ and putting
		$\m=\n+\h$,
		\begin{equation}
			\sum_{\n}\lambda_k(\n)\Delta H_\n f=\sum_{\h}\sum_{\n}\lambda_k(\n)S_{\n+\h}\Delta H_\n f,
		\end{equation}
		so that $\ZH^*_\Lambda(f)\le\sum_\h\sup_k\big|\sum_\n\lambda_k(\n)S_{\n+\h}\Delta H_\n f\big|$.  Fix
		$\h$ and set $g_\h=B_\h f$.  Since $S_\m S_{\n+\h}=0$ unless $\m=\n+\h$, and $S_\m^2=S_\m$, we get
		$S_\m g_\h=S_\m \Delta H_{\m-\h}f$ and hence
		\begin{equation}
			\sum_{\m}\lambda_k(\m-\h)\,S_\m g_\h=\sum_{\n}\lambda_k(\n)\,S_{\n+\h}\Delta H_\n f .
		\end{equation}
		Thus the $\h$-th term equals $S^*_{\Lambda_{-\h}}(B_\h f)$, and \pro{P1} gives
		\begin{equation}
			\big\|S^*_{\Lambda_{-\h}}(B_\h f)\big\|_p\le \big\|S^*_{\Lambda}\big\|_{L^p\to L^p}\|B_\h f\|_p\lesssim \gamma^{\|\h\|_1}\big\|S^*_{\Lambda}\big\|_{L^p\to L^p}\|f\|_p .
		\end{equation}
		Summing over $\h$ completes the proof, and the weak type case is identical.
	\end{proof}
	
	We record the version of \trm{T2} in which the subordinate family is the kernel family itself.  For this
	we need two further hypotheses on the kernels:
	\begin{align}
		&\textbf{K5)}\quad \ZU_n\ZU_n^\pm=\ZU_n^\pm\ZU_n=\ZU_n \quad\text{for every } n,\label{K5}\\
		&\textbf{K6)}\quad \sum_{n\in \ZZ}\left\|\ZU_n f\right\|_2^2\le \eta \cdot \|f\|_2^2 .\label{K6}
	\end{align}
	\begin{corollary}\label{C-smooth}
		Suppose $\{K_n\}$ satisfies K1)--K6).  Then $\{\ZU_\n\}$ is subordinate to itself, and consequently
		$\|\ZU^*_\Lambda\|_{L^p\to L^p}\lesssim\|\ZH^*_\Lambda\|_{L^p\to L^p}$ and
		$\|\ZU^*_\Lambda\|_{L^p\to L^{p,\infty}}\lesssim\|\ZH^*_\Lambda\|_{L^p\to L^{p,\infty}}$ for
		$1<p<\infty$.
	\end{corollary}
	\begin{proof}
		Condition (S1) is K5), tensorized.  For (S2), the map $f\mapsto (\ZU_nf)_{n\in\ZZ}$ is, by K1) and
		\e{u2} with $\beta=\delta/2$, a Calder\'on--Zygmund operator with values in $\ell^2$ --- the exponent $\beta<\delta$ is what makes the $\ell^2$ sum of the smoothness bounds geometric in $n$, which K2) by itself does not --- while K6) provides its $L^2$ bound;
		vector valued Calder\'on--Zygmund theory then yields
		\begin{equation}\label{y27}
			\Big\|\Big(\sum_{n\in \ZZ}|\ZU_n f|^2\Big)^{1/2}\Big\|_r\lesssim \|f\|_r,\quad 1<r<\infty,
		\end{equation}
		see \cite{Graf}*{Ch.~5} or \cite{KLN}.  Iterating \e{y27} in each variable gives \e{S2eq} for
		$\{\ZU_\n\}$, and K4) gives the same for the adjoints.
	\end{proof}

	\section{Proof of \trm{T1}}\label{S4}
	It remains to exhibit a kernel family to which the sharp dyadic block projections $\zT_\n$ of
	\e{sharpblock} are subordinate.  The point to notice is that the kernels of the $\zT_\n$ themselves do
	\emph{not} satisfy K1): the Dirichlet type kernel of a sharp frequency cutoff decays only like
	$|x-y|^{-1}$, so no $\delta>0$ is available.  The remedy is to interpose a smooth
	Littlewood--Paley family, which reproduces $\zT_\n$ exactly.
	
	\begin{proof}[Proof of \trm{T1}]
		Fix an even function $\varphi\in C^\infty_c(\ZR)$ with
		\begin{equation}
			0\le\varphi\le1,\qquad \varphi(\xi)=1 \text{ for }1\le|\xi|\le2,\qquad \supp \varphi\subset\{1/2<|\xi|<4\},
		\end{equation}
		and set $\psi_n(\xi)=\varphi(2^{-n}\xi)$ and
		\begin{equation}
			K_n(x,y)=\Phi_n(x-y),\qquad \Phi_n(x)=2^n\Phi(2^nx),\qquad \Phi=\check\varphi .
		\end{equation}
		Thus $\ZU_n$ is the Fourier multiplier operator with symbol $\psi_n$.  Since $\Phi\in\ZS(\ZR)$ is real
		and even, the family $\{K_n\}$ satisfies K1)--K4) with $\delta=1$: K1) and K2) are the standard
		estimates $|\Phi(x)|+|\Phi'(x)|\lesssim (1+|x|)^{-2}$ rescaled, K3) holds because
		$\int\Phi_n=\psi_n(0)=0$, and K4) is automatic because $K_n(x,y)=K_n(y,x)$.
		
		By construction $\psi_n\equiv1$ on $\{2^n\le|\xi|\le2^{n+1}\}\supset D_n$, so in $d$ variables
		$\prod_j\psi_{n_j}\equiv1$ on $D_\n$, and since $\widehat{\zT_\n f}$ is supported in $D_\n$ we have the
		exact reproducing identities
		\begin{equation}\label{reproduce}
			\zT_\n=\ZU_\n\zT_\n=\zT_\n\ZU_\n ,\qquad \n\in\ZZ^d .
		\end{equation}
		Hence $\{\zT_\n\}$ satisfies (S1) of \df{subord} with band $\nu=0$.  Condition (S2) is the
		Littlewood--Paley inequality for the sharp dyadic decomposition,
		\begin{equation}\label{sharpLP}
			\Big\|\Big(\sum_{\n\in\ZZ^d}|\zT_\n f|^2\Big)^{1/2}\Big\|_r\sim\|f\|_r,\qquad 1<r<\infty ,
		\end{equation}
		which in one variable is the classical theorem of Littlewood--Paley and Marcinkiewicz
		(\cite{Zyg}*{Ch.~XV}, \cite{Ste1}*{Ch.~IV}) and in $d$ variables follows from it by iteration, using
		the vector valued form of the one-dimensional inequality.  Since each $\zT_\n$ is self-adjoint, (S2)
		holds for the adjoints as well.
		
		Finally, the $\zT_\n$ are mutually orthogonal projections, the sets $D_\n$, $\n\in\ZZ^d$, partition
		$\ZR^d$ up to a set of measure zero, so that $\sum_\n\zT_\n=I$, and the family is dilation covariant
		because $\sigma_\h$ dilates the Fourier transform by the factor $2^{\h}$ and $2^{\h}D_\n=D_{\n+\h}$.
		All the hypotheses of the second part of \trm{T2} are met, and \e{T1-strong}, \e{T1-weak} follow.
	\end{proof}

	\section{The periodic case: dyadic blocks of trigonometric Fourier series}\label{S5}
	We now state the analogue of \trm{T1} for trigonometric Fourier partial sums.  Only minor modifications
	of the preceding proofs are needed, and we list them all.
	
	Let $\ZT=\ZR/\ZZ$ and let $\ZN_0=\{0,1,2,\ldots\}$.  Decompose the frequency lattice $\ZZ$ into dyadic
	blocks
	\begin{equation}\label{pblocks}
		\Delta_0=\{0\},\qquad \Delta_n=\{j\in\ZZ:\ 2^{n-1}\le|j|<2^{n}\}\quad (n\ge1),
	\end{equation}
	so that $\ZZ=\bigsqcup_{n\ge0}\Delta_n$ and $\#\Delta_n=2^n$ for $n\ge1$.  For $\n\in\ZN_0^d$ put
	$\Delta_\n=\Delta_{n_1}\times\cdots\times\Delta_{n_d}$ and let $\zT_\n$ be the Fourier projection of
	$L^2(\ZT^d)$ onto the span of $\{e^{2\pi i \j\cdot\x}:\, \j\in\Delta_\n\}$.  On the Haar side, let
	$\Delta H_0$ be the averaging operator $f\mapsto\int_{\ZT}f$ in one variable, let $\Delta H_n$, $n\ge1$,
	be the usual Haar block projections on $[0,1)$, and let $\Delta H_\n$, $\n\in\ZN_0^d$, be their tensor
	products.  Both $\{\zT_\n\}_{\n\in\ZN_0^d}$ and $\{\Delta H_\n\}_{\n\in\ZN_0^d}$ are complete families of
	mutually orthogonal projections on $L^2(\ZT^d)$.
	
	\begin{theorem}\label{T3}
		Let $1<p<\infty$ and let $\Lambda=\{\lambda_k(\n):\,k\in\ZN,\ \n\in\ZN_0^d\}$ satisfy
		$|\lambda_k(\n)|\le1$.  Then
		\begin{align}
			&\big\|\zT^*_\Lambda\big\|_{L^p(\ZT^d)\to L^p(\ZT^d)}\sim \big\|\ZH^*_\Lambda\big\|_{L^p(\ZT^d)\to L^p(\ZT^d)},\label{T3-strong}\\
			&\big\|\zT^*_\Lambda\big\|_{L^p(\ZT^d)\to L^{p,\infty}(\ZT^d)}\sim \big\|\ZH^*_\Lambda\big\|_{L^p(\ZT^d)\to L^{p,\infty}(\ZT^d)}.\label{T3-weak}
		\end{align}
	\end{theorem}
	
	\subsection{Modifications to the proof}
	The proof follows \sect{S2}--\sect{S4} after the four changes listed next.  Only (c) needs a little more attention.  The dilation invariance \e{shiftinv}, on which both halves of the proof of \trm{T2} rest,
	is not available on $\ZT^d$; replacing it occupies \sect{S5shift}.
	
	\emph{\textbf{(a) Kernels.}}  The kernels $K_n(x,y)$, $n\ge0$, are $1$-periodic in each variable, and
	K1), K2), K4) are imposed with $|x-y|$ replaced by the distance $\|x-y\|=\dist(x-y,\ZZ)$ on $\ZT$, and
	only for $\|x-y\|\le1/2$.  The cancellation K3) is imposed for $n\ge1$ only.  This is forced: a complete
	family on $\ZT$ must reproduce the constants, so $K_0$ cannot have mean zero.  The restriction is
	harmless, because K3) enters the proof of \lem{pointwise} only through \e{y13}, which is used only when
	$h\ge0$; since $n\ge 0$, this means $m=n+h=0$ only for the single pair $n=h=0$, and for that pair the
	trivial bound $|T_{0,0}g|\lesssim \MM g=\gamma^{0}\MM g$ supplied by K1) suffices.
	
	\emph{\textbf{(b) Indices.}}  All indices $\n$ range over $\ZN_0^d$; we set $\zT_\n=\Delta H_\n=\ZU_\n=0$
	for $\n\notin\ZN_0^d$, so that the shifts $\h\in\ZZ^d$ in the proof of \trm{T2} continue to make sense.
	The maximal functions $\MM_q$, $\MM_q^S$ are the periodic ones, and the Fefferman--Stein inequality
	\e{u41} and the Haar Littlewood--Paley inequality \e{y21} hold on $\ZT^d$ with the same proofs.
	
	\emph{\textbf{(c) Dilations.}}  On $\ZR^d$ the identity \e{shiftinv} came from the exact dilation
	covariance of the two families $\{\Delta H_\n\}$ and $\{\zT_\n\}$.  On $\ZT^d$ the dilation
	$\sigma_\h(\x)=2^{\h}\x$ is $2^{\|\h\|_1}$-to-one: it produces downward shifts of the coefficient array
	but not upward ones, and the resulting identity acquires an error coming from the lowest block.
	\sect{S5shift} supplies the three shift lemmas that replace \e{shiftinv}, together with the bootstrap
	that the upward shift makes necessary.
	
	\emph{\textbf{(d) The smooth family.}}  In the proof of \trm{T1} the compactly supported bump
	$\varphi$ is replaced by de la Vall\'ee Poussin kernels.  Let
	\begin{equation}
		F_M(x)=\sum_{|j|<M}\Big(1-\frac{|j|}{M}\Big) e^{2\pi ijx}=\frac{1}{M}\left(\frac{\sin(\pi Mx)}{\sin (\pi x)}\right)^2
	\end{equation}
	be the Fej\'er kernel and $W_M=2F_{2M}-F_M$, so that
	\begin{equation*}
		\widehat{W_M}(j)=\left\{
		\begin{array}{rcl}
			1&\hbox{ if }&|j|<M,\\
			2-|j|/M&\hbox{ if }& M\le|j|<2M,\\
			0&\hbox{ if }& |j|\ge 2M.\\
		\end{array}
		\right.
		\end{equation*}
	The definition of $\widehat{W_M}$ above makes sense for $M=1/2$ as well and gives
	$\widehat{W_{1/2}}=\ZI_{\{0\}}$, that is $W_{1/2}\equiv1$.  With this convention put
	\begin{equation}\label{Vn}
		V_0=W_1,\qquad V_n=W_{2^{n}}-W_{2^{n-2}}\ \ (n\ge1),
	\end{equation}
	and $K_n(x,y)=V_n(x-y)$; thus $V_1=W_2-1$.  Then $0\le\widehat {V_n}\le1$,
	\begin{equation}
		\widehat{V_n}\equiv 1 \text{ on } \Delta_n,\qquad \supp\widehat{V_n}\subset \Delta_{n-1}\cup\Delta_n\cup\Delta_{n+1},
	\end{equation}
	and $\widehat{V_n}(0)=0$ for $n\ge1$.  The standard Fej\'er kernel estimates
	\begin{align}
		&|V_n(x)|\lesssim \frac{2^n}{(1+2^n\|x\|)^2},\\
		&|V_n(x)-V_n(y)|\lesssim \frac{2^{2n} \|x-y\|}{(1+2^n\|x\|)^{2}}\quad (2\|x-y\|\le \|x\|)
	\end{align}
	show that $\{K_n\}$ satisfies K1), K2), K4) with $\delta=1$, and K3) for $n\ge1$.  Since
	$\widehat{V_n}\equiv1$ on $\Delta_n$ we again have the exact reproducing identities
	$\zT_n=\ZU_n\zT_n=\zT_n\ZU_n$, so $\{\zT_\n\}$ is subordinate to $\{\ZU_\n\}$ with band $\nu=0$.  Finally,
	\e{sharpLP} is replaced by the periodic Littlewood--Paley inequality for the blocks \e{pblocks}
	(\cite{Zyg}*{Ch.~XV}), tensorized over the $d$ variables.  With these substitutions the proofs of
	\pro{P1} applies unchanged, and so does the proof of \trm{T2} once \e{shiftinv} is replaced as described
	in \sect{S5shift}.
	
	\subsection{Shifts on \texorpdfstring{$\ZT^d$}{the torus}}\label{S5shift}
	For $\h\in\ZZ^d$ write $\Lambda_\h=\{\lambda_k(\n+\h)\}_{k,\,\n\in\ZN_0^d}$, with the convention that
	$\lambda_k(\m)=0$ for $\m\notin\ZN_0^d$; thus $\Lambda_\h$ with $\h\ge0$ is a \emph{downward} shift of
	the array and $\Lambda_{-\h}$ an \emph{upward} one.  The proof of \trm{T2} uses \e{shiftinv} twice: the
	forward inequality \e{main} needs $\|\ZH^*_{\Lambda_\h}\|\lesssim\|\ZH^*_\Lambda\|$, and the reverse
	inequality needs $\|\zT^*_{\Lambda_{-\h}}\|\lesssim\|\zT^*_\Lambda\|$, in both cases for all
	$\h\in\ZZ^d$.
	
	Two normalizations are harmless.  First, both sides of \e{T3-strong} are homogeneous of degree one in
	$\Lambda$, so we may assume $\sup_{k,\n}|\lambda_k(\n)|=1$; testing $\ZH^*_\Lambda$ on a Haar function
	of block $\n_0$ and $\zT^*_\Lambda$ on a character $e^{2\pi i\j\cdot\x}$ with $\j\in\Delta_{\n_0}$, where
	$|\lambda_{k_0}(\n_0)|$ is close to $1$, then gives
	\begin{equation}\label{geq1}
		X:=\big\|\ZH^*_\Lambda\big\|\ge 1,\qquad Y:=\big\|\zT^*_\Lambda\big\|\ge 1 .
	\end{equation}
	Second, we may assume that only finitely many $\lambda_k(\n)$ are nonzero, so that $X,Y<\infty$; the
	general case follows as in \sect{S3}, by Fatou's lemma and the uniform boundedness on $L^p$ of the finite partial sums of $\sum_\n\Delta H_\n$ and $\sum_\n\zT_\n$.  The finiteness of $X$ is what makes the absorption at the end of
	this subsection legitimate.
	
	All three lemmas below are stated for a shift in a single coordinate; the general case follows by
	applying them in each coordinate in turn, which multiplies the constants by a factor depending on $d$
	alone.  We therefore write the proofs for $d=1$ and collect the changes for $d>1$ in \rem{dimd}.
	
	\begin{lemma}[Haar shifts]\label{haarshift}
		For every $h\in\ZZ$ and every array $\Lambda$ with $|\lambda_k(n)|\le1$,
		\begin{equation}
			\big\|\ZH^*_{\Lambda_h}\big\|_{L^p(\ZT)\to L^p(\ZT)}\le \big\|\ZH^*_{\Lambda}\big\|_{L^p(\ZT)\to L^p(\ZT)}+C_p,
		\end{equation}
		with $C_p$ independent of $h$ and of $\Lambda$.
	\end{lemma}
	\begin{proof}
		{\it Downward shifts, $h\ge0$.}  Let $\sigma_hf(x)=f(2^hx)$, a measure preserving $2^h$-to-one map of
		$\ZT$, so that $\|\sigma_hf\|_p=\|f\|_p$.  For $m\ge h$ the map $x\mapsto2^hx$ carries each
		dyadic interval of generation $m$ onto one of generation $m-h$, whence
		\begin{align}
			&\Delta H_m(\sigma_hf)=\sigma_h\big(\Delta H_{m-h}f\big)\quad(m>h),\quad
			\Delta H_m(\sigma_hf)=0\quad(1\le m\le h),\label{haardil}
		\end{align}
		while $\Delta H_0(\sigma_hf)=\int_\ZT f=\Delta H_0f$.  Therefore
		\begin{equation}
			\sum_{m\ge0}\lambda_k(m)\Delta H_m(\sigma_hf)=\lambda_k(0)\Delta H_0f+\sigma_h\Big(\sum_{n\ge1}\lambda_k(n+h)\Delta H_nf\Big),
		\end{equation}
		and taking the supremum over $k$, using $|\sigma_hw|=\sigma_h|w|$,
		\begin{equation}
			\sigma_h\Big(\sup_k\Big|\sum_{n\ge1}\lambda_k(n+h)\Delta H_nf\Big|\Big)\le \ZH^*_\Lambda(\sigma_hf)+|\Delta H_0f| .
		\end{equation}
		Taking $L^p$ norms and adding the $n=0$ term $|\lambda_k(h)\Delta H_0f|\le|\Delta H_0f|$ gives the
		claim with $C_p=2$.
		
		{\it Upward shifts, that is the array $\Lambda_{-h}$ with $h\ge0$.}  Here the dilation is
		unavailable, and we use instead the self-similarity of the dyadic filtration.  Let $I$ be a dyadic
		interval with $|I|=2^{-h}$, let $\varphi_I:[0,1)\to I$ be the increasing affine bijection, and put
		$f_I=g\circ\varphi_I$.  Since $\varphi_I$ carries the dyadic intervals of generation $n$ onto those
		of generation $n+h$ inside $I$,
		\begin{equation}\label{loc}
			\Delta H_n f_I=\big(\Delta H_{n+h}\,g\big)\circ\varphi_I\qquad(n\ge1),
		\end{equation}
		whereas $\Delta H_0f_I=(H_hg)\circ\varphi_I$ with $H_h$ as in \e{r15}.  Consequently
		\begin{equation}
			\sup_k\Big|\sum_{n\ge1}\lambda_k(n)\big(\Delta H_{n+h}g\big)\circ\varphi_I\Big|\le \ZH^*_\Lambda(f_I)+\big|(H_hg)\circ\varphi_I\big| .
		\end{equation}
		Taking norms in $L^p([0,1))$ and using $\int_0^1|w\circ\varphi_I|^p=|I|^{-1}\int_I|w|^p$,
		\begin{equation}
			\Big(\int_I\Big|\sup_k\Big|\sum_{n\ge1}\lambda_k(n)\Delta H_{n+h}g\Big|\Big|^p\Big)^{1/p}\le \big\|\ZH^*_\Lambda\big\|\Big(\int_I|g|^p\Big)^{1/p}+\Big(\int_I|H_hg|^p\Big)^{1/p} .
		\end{equation}
		Taking the $\ell^p$ norm over the $2^h$ dyadic intervals $I$ of length $2^{-h}$ and using Minkowski's inequality and $\|H_hg\|_p\le\|g\|_p$ gives
		the claim for the terms with $n\ge1$.  The entries of $\Lambda_{-h}$ with index $m<h$ vanish, and the
		one remaining term, that with $m=h$, is $\lambda_k(0)\Delta H_hg$, which satisfies $|\Delta H_hg|\le2\MM g$
		pointwise and so contributes at most $C_p\|g\|_p$.
	\end{proof}
	
	\lem{haarshift} is all that \e{main} requires, so the forward inequality
	\begin{equation}\label{fwdper}
		\big\|\zT^*_{M}\big\|\le A\Big(\big\|\ZH^*_{M}\big\|+1\Big)
	\end{equation}
	now holds on $\ZT^d$, with $A=A(d,p)$ and for \emph{every} array $M$ with entries bounded by $1$.  We turn to the reverse
	inequality.  The downward shift of the trigonometric family is again a dilation.
	\begin{lemma}[Trigonometric shifts downward]\label{down}
		For every $h\ge0$ and every array $\Lambda$ with $|\lambda_k(n)|\le1$,
		$\big\|\zT^*_{\Lambda_h}\big\|_{L^p(\ZT)\to L^p(\ZT)}\le\big\|\zT^*_{\Lambda}\big\|_{L^p(\ZT)\to L^p(\ZT)}+2$.
	\end{lemma}
	\begin{proof}
		With $\sigma_h$ as above, $\widehat{\sigma_hf}(j)=\hat f(j/2^h)$ when $2^h\mid j$ and $0$ otherwise.
		Every multiple of $2^h$ lying in $\Delta_{n+h}$ is of the form $2^hj$ with $j\in\Delta_n$, and
		conversely, so
		\begin{equation}\label{trigdil}
			\zT_{n+h}(\sigma_hf)=\sigma_h\big(\zT_nf\big)\quad(n\ge1),\qquad \zT_m(\sigma_hf)=0\quad(1\le m\le h),
		\end{equation}
		and $\zT_0(\sigma_hf)=\zT_0f$.  The proof is now word for word that of the first half of
		\lem{haarshift}.
	\end{proof}
	
	The upward shift is the one point that is genuinely new.  Frequencies cannot be divided; but they can
	be decimated, and this is possible precisely because, \emph{after the positive and the negative
		frequencies have been separated}, the maps $j\mapsto2j$ and $j\mapsto2j+1$ carry
	$\Delta_n\cap\ZZ_{>0}$ bijectively onto the even and the odd part of $\Delta_{n+1}\cap\ZZ_{>0}$.
	\begin{lemma}[Trigonometric shifts upward]\label{up}
		There is a constant $C_p$ such that for every array $\Lambda$ with $|\lambda_k(n)|\le1$,
		\begin{equation}
			\big\|\zT^*_{\Lambda_{-1}}\big\|_{L^p(\ZT)\to L^p(\ZT)}\le C_p\Big(\big\|\zT^*_{\Lambda}\big\|_{L^p(\ZT)\to L^p(\ZT)}+1\Big),
		\end{equation}
		and consequently $\big\|\zT^*_{\Lambda_{-h}}\big\|\lesssim C_p^{\,h}\big(\big\|\zT^*_{\Lambda}\big\|+1\big)$ for every $h\ge0$.
	\end{lemma}
	\begin{proof}
		Let $P_+,P_-$ be the Riesz projections onto the frequencies $j>0$ and $j<0$, and $P_0f=\hat f(0)$;
		each is bounded on $L^p(\ZT)$ for $1<p<\infty$.  Since $P_0g$ is constant, $\zT_{n+1}P_0g=0$ for all
		$n\ge0$, so $P_0$ contributes nothing.  We treat $g_+=P_+g$ and indicate the change for $g_-$ at the
		end.
		
		Define the \emph{decimation operators}
		\begin{equation}\label{psi}
			\widehat{\Psi_0 g}(j)=\hat g(2j),\qquad \widehat{\Psi_1 g}(j)=\hat g(2j+1),\qquad j\in\ZZ .
		\end{equation}
		Both have norm at most $1$ on $L^p(\ZT)$.  Indeed, let $Eg(x)=\tfrac12\big(g(x)+g(x+\tfrac12)\big)$ be
		the projection onto the even frequencies and $M_rg(x)=e^{2\pi irx}g(x)$.  Then $Eg=\sigma_1(\Psi_0g)$,
		so $\|\Psi_0g\|_p=\|\sigma_1\Psi_0g\|_p=\|Eg\|_p\le\|g\|_p$, and $\Psi_1=\Psi_0\circ M_{-1}$.
		
		{\it The decimation identity.}  We claim that for every $n\ge1$,
		\begin{equation}\label{key}
			\zT_{n+1}\,g_+=\sigma_1\big(\zT_n\Psi_0g_+\big)+M_1\sigma_1\big(\zT_n\Psi_1g_+\big).
		\end{equation}
		Compare Fourier coefficients at a frequency $l$.  The first term on the right is carried by the even
		frequencies, with coefficient $\ZI_{\Delta_n}(j)\,\widehat{g_+}(2j)$ at $l=2j$; the second is carried
		by the odd ones, with coefficient $\ZI_{\Delta_n}(j)\,\widehat{g_+}(2j+1)$ at $l=2j+1$.  As
		$\widehat{g_+}$ is supported in $\ZZ_{>0}$, only $l>0$ matters.  For $l=2j>0$,
		\begin{equation}
			j\in\Delta_n\iff 2^{n-1}\le j<2^{n}\iff 2^{n}\le l<2^{n+1}\iff l\in\Delta_{n+1}.
		\end{equation}
		For $l=2j+1>0$, the condition $j\in\Delta_n$ reads $2^{n}\le2j<2^{n+1}$, that is $2^n<l<2^{n+1}+1$;
		since $l$ is odd and $2^{n+1}$ is even this is $2^n<l<2^{n+1}$, and since $2^n$ is even for $n\ge1$ it
		is the same as $l\in\Delta_{n+1}$.  In both cases the right hand side of \e{key} has coefficient
		$\widehat{g_+}(l)$ exactly when $l\in\Delta_{n+1}$, which is \e{key}.
		
		{\it Conclusion.}  Multiplying \e{key} by $\lambda_k(n)$ and summing over $n\ge1$,
		\begin{equation}
			\sum_{n\ge1}\lambda_k(n)\,\zT_{n+1}g_+=\sigma_1\Big(\sum_{n\ge1}\lambda_k(n)\zT_n\Psi_0g_+\Big)+M_1\sigma_1\Big(\sum_{n\ge1}\lambda_k(n)\zT_n\Psi_1g_+\Big).
		\end{equation}
		For any $w$ one has $\sup_k\big|\sum_{n\ge1}\lambda_k(n)\zT_nw\big|\le\zT^*_\Lambda(w)+|\hat w(0)|$.
		Since $|M_1w|=|w|$ and $\|\sigma_1w\|_p=\|w\|_p$, taking first the supremum over $k$ and then $L^p$
		norms gives
		\begin{equation}
			\Big\|\sup_k\Big|\sum_{n\ge1}\lambda_k(n)\zT_{n+1}g_+\Big|\Big\|_p\le\sum_{i=0,1}\Big(\big\|\zT^*_\Lambda\big\|+1\Big)\big\|\Psi_ig_+\big\|_p\le2\Big(\big\|\zT^*_\Lambda\big\|+1\Big)\|g_+\|_p .
		\end{equation}
		The entry of $\Lambda_{-1}$ with $n=0$ contributes $\lambda_k(0)\zT_1g$, and
		$\|\zT_1g\|_p\lesssim\|g\|_p$ because $\zT_1$ has rank two.  For the negative frequencies one
		replaces $\Psi_1$ by $\Psi_1'=\Psi_0\circ M_{+1}$, so that $\widehat{\Psi_1'g}(j)=\hat g(2j-1)$, and
		$M_1$ by $M_{-1}$ in \e{key}: for $l=2j-1<0$ the computation above becomes
		$j\in\Delta_n\iff-2^{n+1}<l<-2^n$, which is $l\in\Delta_{n+1}$ since $-2^n$ is even for $n\ge1$.
		Adding the three pieces of $g=g_++g_-+P_0g$ and using the boundedness of $P_\pm$ completes the proof;
		the final assertion follows by iteration, as $\Lambda_{-h}=(\Lambda_{-(h-1)})_{-1}$.
	\end{proof}
	
	\begin{remark}\label{sharpconst}
		In the argument above, the constant $C_p>1$ of \lem{up} cannot simply be removed: separating the even from the odd
		frequencies already costs a factor $2$, and carrying out the $h$-fold shift in a single step costs
		$2^h$, the number of residues modulo $2^h$.  Since the decay $\gamma^{\|\h\|_1}$ of \pro{P1} always
		has $\gamma\ge\frac12$, the product $\gamma^hC_p^{\,h}$ does not sum.  This is why the proof below is
		a bootstrap rather than a direct summation.  Once \trm{T3} is proved, \e{bdb} gives \lem{up} with a constant that does not depend on $h$.
	\end{remark}
	
	\begin{remark}\label{dimd}
		For $d>1$ one shifts one coordinate at a time.  All the operators used --- $\sigma_h$, $M_r$, $E$,
		$\Psi_i$, $P_\pm$ and the maps $\varphi_I$ --- act in a single variable and are bounded on
		$L^p(\ZT^d)$ by Fubini's theorem, and the block projections factor as
		$\zT_\n=\zT_{n_1}\otimes\cdots\otimes\zT_{n_d}$, so that \e{haardil}, \e{loc}, \e{trigdil} and \e{key}
		hold verbatim in the shifted coordinate, tensored with the identity in the others.  In each of the three lemmas the terms that for $d=1$ are at most $C_p\|g\|_p$ because $|\lambda_k(n)|\le1$ become maximal functions in the remaining variables.  The typical one
		appears in \lem{up}, namely the part of the sum with $n_1=0$,
		$\sum_{\n'}\lambda_k(0,\n')\zT_{(1,\n')}g$.  Writing
		$\zT_1^{(1)}g=e^{2\pi ix_1}a(\x')+e^{-2\pi ix_1}b(\x')$, where
		$\|a\|_{L^p(\ZT^{d-1})},\|b\|_{L^p(\ZT^{d-1})}\le\|g\|_{L^p(\ZT^d)}$ by Minkowski's inequality, this
		term is at most $\zT^*_\Lambda(a\otimes1)+\zT^*_\Lambda(b\otimes1)$, where $a\otimes1$ is $a$ viewed
		as a function on $\ZT^d$ constant in $x_1$; for such a function $\zT_{(0,\n')}(a\otimes1)$ is the
		$\n'$-th block projection of $a$, so this is again controlled by $\|\zT^*_\Lambda\|\,\|g\|_p$.  The others are controlled in the same way.  Let $s\ge0$ and let $u=u(x_1)$ be a character with frequency in $\Delta_s$.  Then $\sup_k\big|\sum_{\n'}\lambda_k(s,\n')\zT_{\n'}v\big|=\zT^*_\Lambda(v\otimes u)$ for every $v=v(\x')$.  Applying this to $v=w(x_1,\cdot)$ for almost every fixed $x_1$ and integrating in $x_1$ gives $\big\|\sup_k\big|\sum_{\n'}\lambda_k(s,\n')\zT_{\n'}w\big|\big\|_p\le\|\zT^*_\Lambda\|\,\|w\|_p$ for every $w\in L^p(\ZT^d)$, where $\zT_{\n'}$ acts in the variables $\x'$.  The same holds for $\Delta H_{\n'}$ and $\ZH^*_\Lambda$, with $u$ in the range of $\Delta H_s$ and $|u|=1$, and for the weak type norms.  For instance, the term with $m=h$ in the upward Haar shift is the case $s=0$, $w=\Delta H_h^{(1)}g$.  Hence for $d>1$ the right hand sides in \lem{haarshift} and \lem{down} have to be replaced by $C\big(\|\ZH^*_\Lambda\|+1\big)$ and $C\big(\|\zT^*_\Lambda\|+1\big)$, where $C=C(d,p)$ does not depend on $\h$; this is all that is used below.
	\end{remark}
	
	\begin{proof}[Proof of \trm{T3}]
		The forward inequality is \e{fwdper}.  For the reverse, keep the notation \e{geq1} and recall from
		the proof of \trm{T2} that
		\begin{equation}\label{needT}
			X\lesssim \sum_{\h\in \ZZ^d}\gamma^{\|\h\|_1}\,\big\|\zT^*_{\Lambda_{-\h}}\big\| .
		\end{equation}
		Write $\h=\h^+-\h^-$ componentwise.  We bound the summands in two ways.  By \lem{down} and \lem{up},
		applied coordinatewise,
		\begin{equation}\label{bda}
			\big\|\zT^*_{\Lambda_{-\h}}\big\|\lesssim C_1^{\|\h^+\|_1}\big(Y+C_2\big),
		\end{equation}
		while by \e{fwdper} followed by \lem{haarshift},
		\begin{equation}\label{bdb}
			\big\|\zT^*_{\Lambda_{-\h}}\big\|\le A\Big(\big\|\ZH^*_{\Lambda_{-\h}}\big\|+1\Big)\lesssim A\big(X+C_3\big),
		\end{equation}
		with $C_3$ independent of $\h$.  The point is that \e{bdb} is uniform in $\h$, whereas \e{bda}
		degrades as $\h^+$ grows.  Since $\sum_{\h\in\ZZ^d}\gamma^{\|\h\|_1}=\big(\frac{1+\gamma}{1-\gamma}\big)^d<\infty$,
		the tail $\varepsilon(H_0)=\sum_{\|\h\|_1>H_0}\gamma^{\|\h\|_1}$ tends to $0$ as $H_0\to\infty$.
		Using \e{bda} for $\|\h\|_1\le H_0$ and \e{bdb} for $\|\h\|_1> H_0$ in \e{needT},
		\begin{equation}
			X\lesssim \Big(\sum_{\|\h\|_1\le H_0}\gamma^{\|\h\|_1}C_1^{\|\h^+\|_1}\Big)\big(Y+C_2\big)+A\,\varepsilon(H_0)\big(X+C_3\big).
		\end{equation}
		Choose $H_0=H_0(d,p,\gamma)$ so large that the implied constant times $A\,\varepsilon(H_0)$ is at most
		$\frac12$.  The first bracket is then a constant depending only on $d$, $p$ and $\gamma$, and since
		$X<\infty$ the term $\frac12X$ may be absorbed, leaving $X\lesssim Y+1\lesssim Y$ by \e{geq1}.  This
		is \e{T3-strong}.  For \e{T3-weak} the same argument applies after the $L^{p,\infty}$ quasi-norm is
		replaced by the equivalent norm $\|f\|_{(p,\infty)}$ used in the proof of \trm{T2}.
	\end{proof}
	
	\begin{remark}
		The bootstrap makes the reverse inequality formally dependent on the forward one.  This is harmless,
		since \e{fwdper} is proved independently, but it does mean that on $\ZT^d$ the two halves of
		\trm{T3} cannot be presented symmetrically, as they are on $\ZR^d$.
	\end{remark}

\section{Proof of \trm{T4}}\label{S6}
	To prove the upper bound in \e{t3}, in view of \trm{T1}, it suffices to establish only the bound
\begin{equation}\label{t4}
		\big\|\ZH^*_\Lambda\big\|_{L^p(\ZR^d)\to L^p(\ZR^d)}\lesssim\big(1+\log N\big)^{d/2}
\end{equation}
for every $\Lambda\in \ZL_N^d$. For the lower bound we will need to construct an array $\Lambda\in \ZL_N^d$ with a reverse inequality in \e{t4}. We will prove the analogous of upper bound \e{t4} for general martingales:  \trm{T8} below.  We will consider the real-line version of $\ZH^*_\Lambda$, the corresponding version on $[0,1]$ can be treated similarly.

Let $1<p<\infty$, and let $\{\ZF_n\}_{n\in\ZZ}$ be a filtration on $\ZR$, that is an increasing sequence of $\sigma$-algebras of measurable sets.  We call functions $g_n\in L^p(\ZR)$, $n\in\ZZ$, a \emph{martingale difference sequence} for $\{\ZF_n\}$ if $g_n$ is $\ZF_n$-measurable and $\int_Ag_n=0$ for every $A\in\ZF_{n-1}$ of finite measure.  If Lebesgue measure is $\sigma$-finite on $\ZF_{n-1}$, the last condition says that the conditional expectation of $g_n$ given $\ZF_{n-1}$ is zero.  We do not assume that it is $\sigma$-finite there, because this fails in general for the filtration generated by the functions $g_n$ themselves.  The same definition is used for functions with values in a Banach space.  Now let $\{g_n^{(k)}; n\in \ZZ\}$, $k=1,2,\ldots,d$, be martingale difference sequences for filtrations $\{\ZF_n^{(k)}\}$, and suppose that
\begin{equation}\label{t2}
	g_\n(\x)=g_{n_1}^{(1)}(x_1)\cdot \cdots \cdot g_{n_d}^{(d)}(x_d),\quad \n\in \ZZ^d,
\end{equation} 
is their tensor product system.  In the next two theorems $\sum_{\n}g_\n$ is the limit in $L^p(\ZR^d)$ of the sums over the cubes $\{\n:\,|n_j|\le m,\ 1\le j\le d\}$ as $m\to\infty$, which is assumed to exist.  It suffices to prove the theorems for finite sums.  The sums with bounded coefficients then converge unconditionally in $L^p$, because the proof of \trm{T5} bounds the norm of such a sum over a finite set $E$ of indices by a constant times $\big\|\big(\sum_{\n\in E}|g_\n|^2\big)^{1/2}\big\|_p$, and $\big(\sum_{\n}|g_\n|^2\big)^{1/2}\in L^p(\ZR^d)$ by the Littlewood--Paley inequality.
\begin{theorem}\label{T8}
	Given product martingale difference system \e{t2} and an array $\Lambda\in \ZL_N^d$.  Then
	\begin{equation}\label{t5}
		\left\|\max_{1\le k\le N}\left|\sum_{\n\in \ZZ^d}\lambda_k(\n)g_\n\right|\right\|_{L^p(\ZR^d)}\lesssim(1+\log N)^{d/2}\left\|\sum_{\n\in \ZZ^d}g_\n\right\|_{L^p(\ZR^d)}.
	\end{equation}
\end{theorem}

\begin{remark}
	Inequality \e{t5} in one-dimension was proved in \cite{Kar1, KKN}, where it was essentially use the Chang-Wilson-Wolff exponential inequality \cite{CWW}: a dyadic martingale whose square function is bounded by $1$ has subgaussian distribution. The proof of \e{t5} applies a quite different argument. First applying the standard bound $\|\lambda\|_\infty\le \|\lambda\|_q\le e\|\lambda\|_\infty$ for a vector $\lambda=(\lambda_1,\ldots,\lambda_N)$ and with a parameter $q\ge \log N$, allows one to transfer the estimate \e{t5} to an estimate for  $\ell^q_N$-valued martingales.  Then a smoothness property of the Banach space $\ell^q_N$ becomes a crucial argument in the proof. 
	
	The matching upper bound cannot come from the Chang--Wilson--Wolff
	inequality, whose one-parameter character is exactly what fails for $d\ge2$.  It comes instead from
	the uniform smoothness of $\ell^q$ for large $q$: taking $q=\log N$ replaces the maximum over $N$
	indices by an $\ell^q$ norm at a cost of a factor $N^{1/q}=e$, and smoothness then tensorizes over the
	$d$ parameters because it is an $L^2$ statement about each variable separately, with the remaining
	variables frozen.
\end{remark}

Call a Banach space $X$ \emph{$D$-smooth} if
\begin{equation}\label{Dsmooth}
	\|x+y\|_X^2+\|x-y\|_X^2\le2\|x\|_X^2+2D^2\|y\|_X^2,\qquad x,y\in X .
\end{equation}
A Hilbert space is $1$-smooth, with equality.  By the sharp two-uniform smoothness inequality of
Ball, Carlen and Lieb \cite{BCL}, $\ell^q$ is $\sqrt{q-1}$-smooth for every $2\le q<\infty$, and the
constant $q-1$ is best possible. For a $D$--smooth Banach space $X$ and
a $X$--valued martingale $M$ with differences $d_j$ and the maximal function $M^*$, one has, for $1\le r<\infty$,
\begin{equation}\label{bdg}
	\|M^*\|_{L^r}\lesssim D\,
	\Big\|\Big(\sum_j\|d_j\|_X^2\Big)^{1/2}\Big\|_{L^r} .
\end{equation}
 The explicit form \e{bdg}, with the constant \emph{linear} in $D$ as well as its optimality is due to Zorin-Kranich \cite[(1.5) and \S1]{ZK}, while the same inequality, without an explicit estimate for the constant on the right-hand side earlier was proved by Burkholder, Davis and Gundy \cite[Thm.~10.60]{Pis}.  We need \e{bdg} for finite sequences of martingale differences $d_j\in L^r(\ZR,X)$ in the sense defined above, with $M_k=\sum_{j\le k}d_j$.  This follows from the case of a probability space: the set where $d_k$ is the first non-zero difference is a countable union of disjoint sets $A\in\ZF_k$ of finite measure, on each of them, with the measure $dx/|A|$, the sequence $M_k,M_{k+1},\ldots$ is a martingale with the initial value $d_k$, and it remains to add up the $r$-th powers of the norms over all $k$ and $A$.  Here $d_k$ has to be counted among the differences; this changes only the implied constant, since $\|d_k\|_X\le\big(\sum_j\|d_j\|_X^2\big)^{1/2}$ and $D\ge1$, as \e{Dsmooth} with $x=0$, $y\ne0$ shows.  The Littlewood--Paley inequality for scalar-valued martingales extends in the same way.
\begin{lemma}\label{ell2smooth}
	If $X$ is $D$--smooth, then so is $\ell^2(X)$, with the same constant $D$.
\end{lemma} 

\begin{theorem}\label{T5}
	Let $X$ be a $D$-smooth Banach space and suppose that $\{g_\n\}$ is the product martingale difference \e{t2}. Then for any vectors $\lambda_\n\in X$, $\n\in \ZZ^d$, with $\|\lambda_\n\|\le 1$,
	\begin{equation}
		\left\|\sum_{\n\in \ZZ^d}\lambda_\n g_{\n}\right\|_{L^p(\ZR^d,X)}\lesssim D^d \left\|\sum_{\n\in \ZZ^d} g_{\n}\right\|_{L^p(\ZR^d)}
	\end{equation}
\end{theorem}
\begin{proof}
	Put
	\begin{align*}
		&S_0=\left\|\sum_{\n\in \ZZ^d}\lambda_\n g_{\n}\right\|_X,\\
		&S_j=\left(\sum_{n_1,\ldots,n_j\in\ZZ}
		\left\|\sum_{n_{j+1},\ldots,n_d\in\ZZ}\lambda_\n  g_{\n}\right\|_X^2\right)^{1/2}, \quad 1\le j\le d
	\end{align*}
	We claim that
	\begin{equation}\label{t1}
		\|S_{j-1}\|_{L^p}\lesssim D\,\|S_j\|_{L^p},\quad 1\le j\le d, 
	\end{equation}
	For $j=1$ it is the inequality 
	\begin{equation}
		\left\|\sum_{\n\in \ZZ^d}\lambda_\n  g_{\n}\right\|_{L^p(\ZR^d,X)}\lesssim D \left\|\left(\sum_{n_1\in\ZZ}
		\left\|\sum_{n_{2},\ldots,n_d\in\ZZ}\lambda_\n  g_{\n}\right\|_X^2\right)^{1/2}\right\|_{L^p(\ZR^d)}
	\end{equation}
	which follows from the inequality \e{bdg} in the variable $x_1$, for fixed values of the other variables and the filtration $\{\ZF^{(1)}_n\}$, with $M$ instead of the maximal martingale $M^*$. 
	Fix $2\le j\le d$ and let $W=\ell^2(X)$ denote the Banach space of $j-1$-dimensional sequences 
	\begin{equation}
		u=\{u_{n_1,\ldots,n_{j-1}}\in X;\, (n_1,\ldots,n_{j-1})\in\ZZ^{j-1} \}
	\end{equation}
	with the norm
	\begin{equation}
		\|u\|_{W}=\left(\sum_{n_1,\ldots,n_{j-1}}\|u_{n_1,\ldots,n_{j-1}}\|_X^2\right)^{1/2}.
	\end{equation}
	Put
	\begin{equation}
		G=\left(\sum_{n_{j},\ldots,n_d\in\ZZ}\lambda_\n  g_{\n}\right)_{n_1,\ldots,n_{j-1}}=\left(\sum_{n_{j}\in\ZZ}\sum_{n_{j+1},\ldots,n_d\in\ZZ}\lambda_\n  g_{\n}\right)_{n_1,\ldots,n_{j-1}}
	\end{equation}
	as a function $G:\ZR^d\to W$ with $\|G\|_W=S_{j-1}$ pointwise.  For fixed values of the variables other than
	$x_j$, the function $G$ is a one--dimensional $W$--valued martingale in $x_j$: each component of the $n_j$-th term below equals $g^{(j)}_{n_j}(x_j)$ times a factor independent of $x_j$, and so is $\ZF^{(j)}_{n_j}$-measurable, with integral zero over the sets of $\ZF^{(j)}_{n_j-1}$ of finite measure.  Its
	differences
	\begin{equation}
		\sum_{n_{j+1},\ldots,n_d\in\ZZ}\lambda_\n  g_{\n},\quad n_j\in \ZZ.
	\end{equation}
	By \lem{ell2smooth} the space $W$ is $D$--smooth, so \e{bdg} applies in the variable $x_j$;
	raising it to the $p$-th power and integrating in the remaining variables gives
	\begin{align*}
		\big\|S_{j-1}\big\|_{L^p(\ZR^d)}&=\|G\|_{L^p(\ZR^d;W)}\\
		&\lesssim D\,\Big\|\Big(\sum_{n_j\in \ZZ}\big\|\sum_{n_{j+1},\ldots,n_d\in\ZZ}\lambda_\n g_{\n}\big\|_W^2\Big)^{1/2}\Big\|_{L^p(\ZR^d)}\\
		&= D\,\Big\|\Big(\sum_{n_j\in \ZZ}\sum_{n_{1},\ldots,n_{j-1}\in\ZZ}\big\|\sum_{n_{j+1},\ldots,n_d\in\ZZ}\lambda_\n  g_{\n}\big\|_X^2\Big)^{1/2}\Big\|_{L^p(\ZR^d)}\\
		&= D\,\big\|S_j\big\|_{L^p(\ZR^d)},
	\end{align*}
	which is the claim. Iterating \e{t1}, started from $S_0$, we obtain 
	\begin{align}
		\left\|\sum_{\n\in \ZZ^d}\lambda_\n g_{\n}\right\|_{L^p(\ZR^d,X)}&= \|S_0\|_{L^p(\ZR^d)}\\
		&\lesssim D^d\|S_d\|_{L^p(\ZR^d)}\\
		&\le D^d\left\|\left(\sum_{\n\in \ZZ^d}|g_{\n}|^2\right)^{1/2}\right\|_{L^p(\ZR^d)}\\
		&\lesssim D^d\left\|\sum_{\n\in \ZZ^d}g_{\n}\right\|_{L^p(\ZR^d)}
	\end{align}
	where the middle inequality uses $S_d=\big(\sum_\n\|\lambda_\n\|_X^2|g_\n|^2\big)^{1/2}\le\big(\sum_\n |g_\n|^2\big)^{1/2}$, which is where the hypothesis $\|\lambda_\n\|_X\le1$ enters, and the last one is the product Littlewood--Paley inequality for scalar-valued martingales.
\end{proof}
\begin{proof}[Proof of \trm{T8}]
Put $q=\max\{2,\log N\}$ and $X=\ell^q_N$, which is $\sqrt{q-1}$--smooth by
	\cite{BCL}. Put
	\begin{align}
		&\bar \lambda_\n=(\lambda_1(\n),\ldots, \lambda_N(\n))\in X, \\
		&G=\sum_{\n} \bar \lambda_\n g_\n=\left(\sum_\n\lambda_1(\n)g_\n,\ldots,\sum_\n\lambda_N(\n)g_\n\right).
	\end{align}
	The latter can be considered as functions from $\ZR^d$ into $X$. As $|\lambda_k(\n)|\le1$ and $q\ge\log N$, $\left\|\bar \lambda_\n\right\|_X\le N^{1/q}\le e$.	Thus applying the pointwise bound 
	\begin{equation}
		\max_{1\le k\le N}\left|\sum_{\n\in \ZZ^d}\lambda_k(\n)g_\n\right|\le \|G\|_X
	\end{equation}
	as well as \trm{T5} for the vectors $e^{-1}\bar \lambda_\n$, we obtain
	\begin{equation}
		\left\|\max_{1\le k\le N}\left|\sum_{\n\in \ZZ^d}\lambda_k(\n)g_\n\right|\right\|_{L^p(\ZR^d)}\le 	\|G\|_{L^p(\ZR^d,X)}\lesssim(q-1)^{d/2} \left\| \sum_{\n\in \ZZ^d}g_\n\right\|_{L^p(\ZR^d)}
	\end{equation}
	Since $q-1\le1+\log N$ we complete the proof of the upper bound.
\end{proof}
\begin{proof}[Proof of \trm{T4}] The upper bound follows from \trm{T8} and its proof, applied to $g_\n=\Delta H_\n f$ with $f\in L^p(\ZR^d)$.  For $d\ge2$ these functions are in general not of the product form \e{t2}, but the proofs of \trm{T5} and \trm{T8} use that form only to know that, for each $j$ and for fixed values of the other variables and indices, $\{g_\n\}_{n_j\in\ZZ}$ is a martingale difference sequence in $x_j$ for a filtration that does not depend on these values; for $\Delta H_\n f$ this is the dyadic filtration. The lower bound in one dimension is, for $p=2$, a well-known consequence of the inequality of Nikishin and Ul{\cprime}yanov \cite{NiUl}; see also \cite{KaSa}*{\S3.5, Lemma 1}.  The case of a general $p$ follows from the case $p=2$ by interpolation against the upper bound already proved, as we check below.  The high dimensional case is then a direct tensorization of the one-dimensional extremal configuration.
	We may assume that $N\ge2^d$: for $2\le N<2^d$ one has $(1+\log N)^{d/2}\sim_d1$, while testing $\ZH^*_\Lambda$ on a single Haar function shows that the left side of \e{t3} is $\ge1$.  Put $N_1=\lfloor N^{1/d}\rfloor$, so that $N_1\ge2$ and $N_1^d\le N$; moreover $N_1>N^{1/d}-1\ge N^{1/d}/2$, whence $\log N_1>\frac1d\log N-\log2$ and therefore $\log N_1\gtrsim_d 1+\log N$.  Let the function $F$ on $\ZR$, and arrays
	$\eta_1,\ldots,\eta_{N_1}$ with values in $\{0,1\}$ form the one-dimensional extremal example, that is
	\begin{equation}\label{onefactor}
		\left\|\max_{1\le i\le N_1}\left|\sum_{n\in\ZZ}\eta_i(n)\Delta H_nF\right|\right\|_{L^p(\ZR)}\ge c_p\,\sqrt{\log N_1}\,\|F\|_{L^p(\ZR)} .
	\end{equation}
	That \e{onefactor} holds for every $1<p<\infty$, and not only for $p=2$, is a consequence of
	the upper bound \e{t4}.  Indeed, write
	\begin{equation*}
		Uf=\max_{1\le i\le N_1}\Big|\sum_{n\in\ZZ}\eta_i(n)\Delta H_nf\Big| ,
	\end{equation*}
	a sublinear operator to which \e{t4} with $d=1$ applies, so that
	$\|U\|_{L^r\to L^r}\lesssim_r\sqrt{1+\log N_1}$ for every $1<r<\infty$.  Given $p\neq2$, pick
	$r$ on the other side of $2$ from $p$ and interpolate between $L^p$ and $L^r$ at the exponent
	$2$; the Marcinkiewicz theorem (\cite{Zyg}*{Ch.~XII}) gives
	\begin{equation*}
		\big\|U\big\|_{L^2\to L^2}\lesssim \big\|U\big\|_{L^p\to L^p}^{1-\theta}\,\big\|U\big\|_{L^r\to L^r}^{\theta},
		\qquad \tfrac12=\tfrac{1-\theta}{p}+\tfrac{\theta}{r},
	\end{equation*}
	and the case $p=2$ of \e{onefactor} together with
	$\|U\|_{L^r\to L^r}\lesssim\sqrt{1+\log N_1}$ forces
	$\|U\|_{L^p\to L^p}\gtrsim\sqrt{\log N_1}$, which is \e{onefactor}.  Compare
	\cite{KaKa}*{Cor.~1.2}, where the same interpolation is used for wavelet type systems.  
	Let
	\begin{align*}
		&f(\x)=F(x_1)\cdots F(x_d),\qquad
		\lambda_{\mathbf i}(\n)=\eta_{i_1}(n_1)\cdots\eta_{i_d}(n_d),\\
		&\mathbf i=(i_1,\ldots,i_d)\in\{1,\ldots,N_1\}^d,\qquad A_iF:=\sum_{n\in\ZZ}\eta_i(n)\Delta H_nF .
	\end{align*}
	Then $|\lambda_{\mathbf i}(\n)|\le1$ and the array $\Lambda=\{\lambda_{\mathbf i}\}$ has
	$N_1^d\le N$ members, so $\Lambda\in\ZL_N^d$.  Since $\Delta H_\n$ is the tensor product of the
	one-dimensional block projections and $\lambda_{\mathbf i}$ is a product, so is the transform:
	\begin{equation*}
		\sum_{\n\in\ZZ^d}\lambda_{\mathbf i}(\n)\,\Delta H_\n f=(A_{i_1}F)(x_1)\cdots(A_{i_d}F)(x_d).
	\end{equation*}
	The $d$ maxima are now taken over disjoint groups of variables, and the factors are non-negative
	after taking moduli, so the maximum factorizes:
	\begin{equation}\label{factorized}
		\ZH^*_\Lambda f(\x)=\prod_{j=1}^{d}\,\max_{1\le i\le N_1}\big|A_iF(x_j)\big| .
	\end{equation}
	A function of the product form \e{factorized} has $L^p(\ZR^d)$ norm equal to the product of the
	$L^p(\ZR)$ norms of its factors, whence by \e{onefactor}
	\begin{align}
		\big\|\ZH^*_\Lambda f\big\|_{L^p(\ZR^d)}&\gtrsim(\log N_1)^{d/2}\,\|F\|_{L^p(\ZR)}^d\\
		&=(\log N_1)^{d/2}\,\|f\|_{L^p(\ZR^d)}\\
		&\gtrsim (1+\log N)^{d/2}\,\|f\|_{L^p(\ZR^d)} .
	\end{align}
	This completes the proof.  
\end{proof}

\begin{remark}\label{dsharp}
	For $d\ge3$, \e{t3} shows that the Menshov--Rademacher bound $\log N$, valid for maximal
	\emph{partial sums} of an orthogonal series, has no analogue for maximal transforms with
	arbitrary bounded coefficient arrays: already for $d=3$ the common value in \e{t3} exceeds
	$\log N$.  The nesting of partial sums, on which the Menshov--Rademacher bisection rests, is
	destroyed by passing to arbitrary arrays.
\end{remark}

\section{Weyl multipliers and almost everywhere convergence}\label{S7}
Let $\Phi=\{\phi_n\}_{n\ge1}\subset L^2(0,1)$ be an orthonormal system.  A sequence $w(n)\nearrow\infty$
of positive numbers is an \emph{a.e.\ convergence Weyl multiplier} for $\Phi$ if every series
\begin{equation}\label{t6}
	\sum_{n\ge1}a_n\phi_n
\end{equation}
whose coefficients satisfy
\begin{equation}\label{t7}
	\sum_{n\ge1}|a_n|^2w(n)<\infty
\end{equation}
converges almost everywhere; see \cite{KaSa} or \cite{KaSt}.  The Menshov--Rademacher theorem (\cite{Men}, \cite{Rad})
states that $w(n)=\log^2n$ is a Weyl multiplier for every orthonormal system, and Menshov showed in the
same paper that no $w(n)=o(\log^2n)$ has this property.  Here and below the weights $\log n$ and $\log^2n$ are to be read as $\log(n+1)$ and $\log^2(n+1)$, which are positive for every $n\ge1$.

The following two definitions are classical.  A sequence $w(n)$ is an \emph{RC-multiplier} for $\Phi$ if it is a Weyl multiplier for every system
$\{\phi_{n_k}\}$ obtained from $\Phi$ by passing to a subsequence in an arbitrary order; and $w(n)$ is a
\emph{UC-multiplier} for $\Phi$ if, under condition \e{t7}, the series \e{t6} converges
a.e.\ after every rearrangement of its terms.  By Orlicz \cite{Orl} and Tandori \cite{Tan}, a
non-decreasing $\lambda(n)$ makes $\lambda(n)\log^2n$ a UC-multiplier for every orthonormal system if and
only if $\sum_{n\ge2} (n\lambda(n)\log n)^{-1}<\infty$.

For the classical systems the relevant scale is $\log n$ rather than $\log^2 n$.  The systematic study of a.e.\ convergence of
general orthogonal series goes back to Kolmogorov and Menshov \cite{Kol}.  That $w\equiv1$ fails to be an
RC-multiplier for the trigonometric system was observed by Kolmogorov, who did not publish a proof
(see \cite{Uly8}), and was proved by Zahorski \cite{Zag}; Ul{\cprime}yanov \cite{Uly6, Uly7} established the same for the Haar and Walsh systems, and
Olevskii \cite{Ole} showed that the phenomenon is common to all complete orthonormal systems.
Ul{\cprime}yanov \cite{Uly1, Uly4, Uly3} then determined the exact growth for the Haar system.
\begin{OldTheorem}[Ul{\cprime}yanov, \cite{Uly3}]\label{OT1}$\,$
	
	1) The sequence $\log n$ is an RC-multiplier for the Haar system,
	
	2) a non-decreasing sequence $w(n)$ is
	a UC-multiplier for the Haar system if and only if
	\begin{equation}\label{a4}
		\sum_{n=1}^\infty\frac{1}{nw(n)}<\infty.
	\end{equation}
\end{OldTheorem}
\begin{remark}
	Subsequently, Poleshchuk \cite{Pol} proved that if an orthonormal system satisfies the first assertion of \trm{OT1}, then every non-decreasing sequence $w(n)$ satisfying \e{a4} is a UC-multiplier for it.
\end{remark}

Analogues of the second assertion of \trm{OT1} for the Franklin, Ciesielski and Str\"omberg wavelet type systems are due to Gevorkyan
\cite{Gev, Gev1, Gev2}. For general wavelet-type systems, both assertions of \trm{OT1} were established in \cite{KaKa} by the first two authors and in \cite{KaMe} by the second author in collaboration with Melkumyan. Moreover,  \cite{KaKa} proves the full analog of \trm{OT1} for orthonormal systems of non-overlapping polynomials with respect to arbitrary wavelet type systems.
For the trigonometric and Walsh systems the problem, raised by Ul{\cprime}yanov \cite{Uly5} in 1964 and repeated
in \cite{Uly4, Uly8, Uly9}, is still open: no RC-multiplier $w(n)=o(\log^2n)$ is known for either system.
On the side of lower bounds, Bochkarev \cite{Boch2, Boch} and Nakata \cite{NaK3} proved independently
that a non-decreasing $w(n)$ failing \e{a4} is not a UC-multiplier for the Walsh system; the corresponding
statement for the trigonometric system was obtained by the second author \cite{Kar2, Kar3}.  See also \cite{Mor, Tan2, Tan3, NaK1, NaK2, NaK5, Seroj}.

Following \cite{Kar1} one isolates a third variant of multipliers.  Given $\Phi$, an orthonormal system of
\emph{non-overlapping polynomials} with respect to $\Phi$ is a system
\begin{equation}
	p_m(x)=\sum_{j\in G_m}a_j\phi_j(x),\qquad m=1,2,\ldots,
\end{equation}
where the $G_m$ are pairwise disjoint finite sets of indices; and $w(n)$ is a \emph{PC-multiplier} for
$\Phi$ if it is a Weyl multiplier for every such system.  Taking each $G_m$ to be a singleton shows that
a PC-multiplier is an RC-multiplier.  By \cite{Kar1} $\log n$ is a PC-multiplier for every system of
martingale differences with one function for each $\sigma$-algebra, and it is optimal for the Haar system; by \cite{KaKa} the same is
true for arbitrary wavelet type systems.

The following assertion in one dimension was proved in \cite{KLN}.  It is obtained by combining
\trm{T3} with the one-dimensional case of \trm{T8}, which goes back to \cite{Kar1, KKN}.

We first fix the class of index sets to which it applies.  Let
$\mathbf r(m)=(r_1(m),\ldots,r_d(m))\in \ZN_0^d$, $m\ge1$, be non-decreasing in $m$ in each coordinate,
with $r_i(m)\to\infty$ for every $i$, and set
\begin{equation}\label{rect}
	R_m=\{\n\in \ZN_0^d:\ n_i\le r_i(m),\ 1\le i\le d\},\qquad U_m=R_m\setminus R_{m-1}\quad (R_0=\emptyset).
\end{equation}
Thus $\{U_m\}_{m\ge1}$ is the partition of $\ZN_0^d$ into the successive shells of an increasing
sequence of coordinate rectangles; the choice $r_i(m)=m-1$, that is $U_m=\{\n:\, \|\n\|_\infty=m-1\}$, is
admissible, and so is any scheme that refines the coordinates one at a time.  The point of \e{rect} is
that, by the definitions of \sect{S5} and the telescoping identity $\sum_{0\le n\le r}\Delta H_n=H_r$ in each variable,
\begin{equation*}
	\sum_{j\le m}\ \sum_{\n\in U_j}\Delta H_\n=\sum_{\n\in R_m}\Delta H_\n
	=H_{r_1(m)}\otimes\cdots\otimes H_{r_d(m)}=:\ZE_m
\end{equation*}
is the conditional expectation onto the $\sigma$-algebra generated by the dyadic rectangles
$I_{r_1(m)}\times\cdots\times I_{r_d(m)}$, and that these $\sigma$-algebras increase with $m$ and so form a
filtration.  For $d\ge2$ it is the rectangular form of $R_m$ that is responsible for this: an arbitrary
increasing sequence of down-sets in $\ZN_0^d$ will not do, since the range of $\sum_{\n\in R}\Delta H_\n$
has to be an algebra.  For instance, with $d=2$ the down-set $R=\{(0,0),(1,0),(0,1)\}$ fails: its range is spanned by $1$, $h\otimes1$ and $1\otimes h$, and does not contain their product $h\otimes h$.

Consequently, if for each $\n\in \ZN_0^d$ we fix an orthonormal basis of the range of $\Delta H_\n$ and
list these bases in the order of the shells $U_1,U_2,\ldots$, we obtain a complete orthonormal system
\begin{equation}\label{ONMDS}
	\ZD=\{\varphi_1,\varphi_2,\ldots\}\subset L^2(\ZT^d)
\end{equation}
which is a system of martingale differences with respect to $\{\ZE_m\}$: a $\varphi$ belonging to the
range of some $\Delta H_\n$ with $\n\in U_m$ satisfies $\ZE_m\varphi=\varphi$ and $\ZE_{m-1}\varphi=0$.

\begin{corollary}\label{C1}
	Let $\{U_m\}$ be as in \e{rect}, and let $G_1,G_2,\ldots\subset \ZZ^d$ be pairwise disjoint finite
	sets of frequencies such that each $G_m$ is a union of some of the sets
	$\bigcup_{\n\in U_j}\Delta_\n$, $j=1,2,\ldots$.  If
	\begin{equation}\label{r33}
		P_m(\x)=\sum_{\j\in G_m}c_\j\, e^{2\pi i\,\j\cdot\x},\qquad \x\in \ZT^d, \quad m=1,2,\ldots,
	\end{equation}
	is an orthonormal system of $d$-dimensional trigonometric polynomials, then $w(n)=\log n$ is a
	PC-multiplier --- and in particular a Weyl multiplier and an RC-multiplier --- for the system
	$\{P_m\}$.
\end{corollary}
\begin{proof}
	By the standard argument of \cite{Kar1, KaKa} it suffices to prove the maximal inequality
	\begin{equation}\label{t8}
		\left\|\max_{1\le m\le n}\left|\sum_{k=1}^ma_k P_k\right|\right\|_2\lesssim \sqrt{\log n}\left(\sum_{k=1}^n|a_k|^2\right)^{1/2},\qquad n\ge2 .
	\end{equation}
	
	\emph{Reduction to the Haar side.}  For $k\ge1$ set $B_k=\{\n\in \ZN_0^d:\, \Delta_\n\subset G_k\}$, so
	that $G_k=\bigsqcup_{\n\in B_k}\Delta_\n$ and the $B_k$ are pairwise disjoint.  Fix $n\ge2$ and
	$a_1,\ldots,a_n$, and put $f=\sum_{k\le n}a_kP_k$, so that $\|f\|_2=(\sum_{k\le n}|a_k|^2)^{1/2}$ by the
	orthonormality of $\{P_k\}$.  Define the array $\Lambda=\{\lambda_m(\n)\}$ by
	\begin{equation*}
		\lambda_m(\n)=\ZI\big[\n\in B_1\cup\cdots\cup B_m\big]\quad(1\le m\le n),\qquad \lambda_m\equiv0\quad(m>n),
	\end{equation*}
	so that $|\lambda_m(\n)|\le1$.  Clearly we have
	\begin{equation}
		\sum_{\n\in \ZN_0^d}\lambda_m(\n)\,\zT_\n f=\sum_{k\le m}a_kP_k,\qquad 1\le m\le n .
	\end{equation}
	The left hand side of \e{t8} is therefore $\|\zT^*_\Lambda f\|_2\le\|\zT^*_\Lambda\|_{L^2\to L^2}\|f\|_2$,
	and by \trm{T3},
	\begin{equation*}
		\big\|\zT^*_\Lambda\big\|_{L^2\to L^2}\lesssim \big\|\ZH^*_\Lambda\big\|_{L^2\to L^2} .
	\end{equation*}
	Thus \e{t8} follows once we show that $\|\ZH^*_\Lambda\|_{L^2\to L^2}\lesssim\sqrt{\log n}$. 
	
	\emph{The Haar side.}  Let $g\in L^2(\ZT^d)$ and put $\psi_l=\sum_{\n\in U_l}\Delta H_\n g$ for $l\ge1$, so that
	$\psi_1=\ZE_1g$ and $\psi_l=\ZE_lg-\ZE_{l-1}g$ for $l\ge2$.  By the hypothesis on $G_k$ each $B_k$ is a finite union of
	shells $U_l$.  Hence for $1\le m\le n$ the function $\lambda_m$ is constant on each non-empty shell $U_l$; let $\mu_m(l)\in\{0,1\}$
	be its value there, and put $\mu_m(l)=0$ if $U_l=\emptyset$.  Only finitely many of the numbers $\mu_m(l)$ are non-zero, and
	\begin{equation}
		\sum_{\n\in\ZN_0^d}\lambda_m(\n)\,\Delta H_\n g=\sum_{l\ge1}\mu_m(l)\,\psi_l ,\qquad 1\le m\le n .
	\end{equation}
	The functions $\psi_l$, $l\ge2$, are the differences of the martingale $\{\ZE_lg\}_{l\ge1}$ on the probability space
	$\ZT^d$.  We apply the one-parameter case of \trm{T8} to them, that is with $1$ in place of $d$, and with $p=2$ and $N=n$.  That theorem is stated for functions on the real line,
	but for one parameter and $p=2$ the only facts about martingales in the proofs of \trm{T5} and \trm{T8} are \e{bdg} and the orthogonality of the differences, which replaces the Littlewood--Paley inequality,
	and both hold on every probability space.  The term with $l=1$, which contains the mean of $g$, is at most $|\psi_1|$ in absolute
	value, and $\|\psi_1\|_2\le\|g\|_2$.  As the $\psi_l$ are mutually orthogonal and $\sum_{l\ge1}\|\psi_l\|_2^2\le\|g\|_2^2$,
	we obtain
	\begin{equation}
		\begin{aligned}\big\|\ZH^*_\Lambda g\big\|_2&\le\|\psi_1\|_2+\Big\|\max_{1\le m\le n}\Big|\sum_{l\ge2}\mu_m(l)\,\psi_l\Big|\Big\|_2\\
		&\lesssim\|g\|_2+(1+\log n)^{1/2}\Big(\sum_{l\ge2}\|\psi_l\|_2^2\Big)^{1/2}\lesssim\sqrt{\log n}\,\|g\|_2 ,\end{aligned}
	\end{equation}
	which is the required bound.  This proves \e{t8}.
	
	\emph{From \e{t8} to the PC-multiplier property.}  The hypotheses of the corollary are stable under
	passing to non-overlapping polynomials.  Indeed, if $\Gamma_1,\Gamma_2,\ldots$ are pairwise disjoint
	finite sets of indices and $p_i=\sum_{m\in\Gamma_i}\alpha_mP_m$ with $\sum_{m\in\Gamma_i}|\alpha_m|^2=1$,
	then each $p_i$ is again of the form \e{r33}, with $G_m$ replaced by the pairwise disjoint sets
	$\bigcup_{m\in\Gamma_i}G_m$, and these are again unions of the sets $\bigcup_{\n\in U_j}\Delta_\n$.
	Hence \e{t8} holds for $\{p_i\}$ as well, so that $\log n$ is a Weyl multiplier for every system of
	non-overlapping polynomials with respect to $\{P_m\}$, that is, a PC-multiplier for $\{P_m\}$.  As
	observed above, a PC-multiplier is an RC-multiplier, and taking each $\Gamma_i$ to be a singleton shows
	that it is a Weyl multiplier for $\{P_m\}$ itself.
\end{proof}
Combining \cor{C1} with the remark following \trm{OT1} gives the unconditional convergence counterpart.
\begin{corollary}\label{C2}
	If a non-decreasing sequence $w(n)$ satisfies \e{a4}, then $w(n)$ is a
	UC-multiplier for every system \e{r33} satisfying the hypothesis of \cor{C1}.
\end{corollary}

\section*{AI Usage Statement} 
Arguments in Sections 5 and 6 were generated with the assistance of AI tools. The authors reviewed and edited the content as needed and take full responsibility for the results presented. 
In addition, Claude AI agents, in parallel, edited the entire document for grammar, spelling, and clarity. 
Agents also \href{https://github.com/lacey-gatech/Kamont-Karagulyan-Lacey-Fourier-Haar}{formalized} the paper. During this work they found errors in statements and proofs in Sections 1--3 and 5--7, and corrected them in the text; 
in particular, they rewrote the part of the proof of \cor{C1} that concerns the Haar system. 

\bibliographystyle{plain}

\end{document}